\documentclass[12pt]{extarticle}
\usepackage[T1]{fontenc}
\usepackage[margin=1in]{geometry}
\usepackage{amsmath,amssymb,amsthm,mathtools,times}
\usepackage[colorlinks=true,linkcolor=blue,citecolor=blue,urlcolor=blue]{hyperref}

\allowdisplaybreaks[1]
\numberwithin{equation}{section}
\newtheorem*{theorem}{Main theorem}
\newtheorem{lemma}{Lemma}[section]
\newtheorem{proposition}[lemma]{Proposition}
\newtheorem{corollary}[lemma]{Corollary}

\newcommand{\beq}{\begin{equation}}
\newcommand{\eeq}{\end{equation}}
\long\def\bal#1\eal{\begin{aligned} #1\end{aligned}}
\long\def\ba#1\ea{\begin{align}#1\end{align}}
\long\def\bas#1\eas{\begin{align*}#1\end{align*}}

\newcommand{\R}{\mathbb R}
\newcommand{\HH}{\mathcal H}
\newcommand{\MM}{\mathcal M}
\newcommand{\II}{\mathcal I}
\newcommand{\LL}{\mathcal L}
\newcommand{\EE}{\mathcal E}
\newcommand{\VV}{\boldsymbol{\mathcal V}}

\newcommand{\vect}[1]{\textbf{\upshape #1}}
\newcommand{\bx}{\vect x}
\newcommand{\by}{\vect y}
\newcommand{\bz}{\vect z}
\newcommand{\bX}{\vect X}
\newcommand{\bxi}{\boldsymbol\xi}
\newcommand{\bzero}{\vect 0}
\newcommand{\bu}{\vect u}
\newcommand{\bU}{\vect U}
\newcommand{\bK}{\vect K}
\newcommand{\bh}{\vect h}
\newcommand{\bP}{\vect P}
\newcommand{\bR}{\vect R}

\newcommand{\dd}{\,d}
\newcommand{\dx}{\dd\bx}
\newcommand{\dy}{\dd\by}
\newcommand{\dxi}{\dd\bxi}
\newcommand{\intR}{\int_{\R^2}}
\newcommand{\iintR}{\iint_{\R^2\times\R^2}}
\newcommand{\Lx}[1]{L^{#1}_{\bx}(\R^2)}
\newcommand{\Lxi}[1]{L^{#1}_{\bxi}(\R^2)}

\newcommand{\pt}{\partial_t}
\newcommand{\ptheta}{\partial_\theta}
\newcommand{\Dxi}{D_{\bxi}}
\newcommand{\invDelta}{\Delta^{-1}}
\DeclareMathOperator{\Div}{div}

\newcommand{\pa}[1]{\left(#1\right)}
\newcommand{\sqb}[1]{\left[#1\right]}
\newcommand{\abs}[1]{\left|#1\right|}
\newcommand{\norm}[1]{\left\|#1\right\|}
\newcommand{\set}[1]{\left\{#1\right\}}

\newcommand{\ls}{\lesssim}
\newcommand{\br}[1]{\langle #1\rangle}
\newcommand{\brxi}{\br\bxi}
\newcommand{\sqrtnut}{\sqrt{\nu t}}
\newcommand{\wtd}{\widetilde}
\newcommand{\us}{\underset}
\newcommand{\ub}{\underbrace}
\newcommand{\half}{\frac12}
\newcommand{\term}[1]{(\mathrm{#1})}

\title{\vspace{-1.7em}From Navier--Stokes to point vortex dynamics\\ without asymptotic expansions}

\author{%
Trinh T. Nguyen\thanks{\raggedright School of Mathematical Sciences, Shanghai Jiao Tong
University, Shanghai, China. Email:~\texttt{q0004349@sjtu.edu.cn}.}}

\hypersetup{
pdftitle={From Navier–Stokes to point vortex dynamics without asymptotic expansions},
pdfauthor={Trinh T. Nguyen}
}

\date{\today}

\begin{document}
\maketitle
\vspace{-1.7em}

\begin{abstract}
We study the inviscid limit of the two-dimensional Navier--Stokes equations
with initial vorticity given by a linear combination of $N$ Dirac masses.
On any fixed time interval preceding a collision, we recover Gallay's $O_T(\nu t)$
bound on the weighted $L^2$ distance between each rescaled vortex profile $W_i$
and the Oseen profile $G$, with the stronger Gaussian weight $e^{\beta|\bxi|^2}$
for some $\beta > 0$.
The proof requires no asymptotic expansion of the vorticity.
The key step is a sharp estimate for the second moment
of the remainder $f_i = W_i - G$.
To gain a factor of $\nu$, we exploit the rapid rotation of each vortex by solving
an adjoint equation  associated with the Euler operator linearized about
the Oseen vortex.
Estimates for the relative entropy and Fisher information allow us to control
the velocity induced by the remainder.
We use this velocity estimate to construct  a modified Gaussian supersolution,
which yields the uniform Gaussian decay needed to bound the higher moments
of the vortex profiles.
\end{abstract}

\tableofcontents

\section{Introduction}

We consider the two-dimensional Navier--Stokes equations in vorticity form
\beq\label{ns}
  \pt\omega + \bu\cdot\nabla\omega = \nu\Delta\omega, \qquad
  \bu = \bK*\omega
  \quad \text{in }(0,\infty)\times\R^2, \qquad
  \omega(0) = \sum_{i = 1}^N\Gamma_i\delta_{\bz_i(0)}.
\eeq
Here $\nu > 0$ is the viscosity and $\bK(\bx) = \frac{\bx^\perp}{2\pi|\bx|^2}$
is the Biot--Savart kernel, with $\bx^\perp = (-x_2,x_1)$ for $\bx \ne \bzero$.
The $N \ge 2$ vortices have distinct initial positions $\bz_1(0),\ldots,\bz_N(0) \in \R^2$
and circulations $\Gamma_1,\ldots,\Gamma_N \in \R\setminus\{0\}$.

Gallagher and  Gallay \cite{GG} proved that \eqref{ns} has a unique solution $\omega$
with uniformly  bounded $\Lx 1$ norm.
Following Gallay \cite{Ga}, we write
\beq\label{ns-split}
  \omega = \sum_{i = 1}^N\Gamma_i w_i, \qquad
  \pt w_i + \bu\cdot\nabla w_i = \nu\Delta w_i, \qquad
  w_i(0) = \delta_{\bz_i(0)}.
\eeq

The point vortex trajectories $\bz_1,\ldots,\bz_N$ satisfy
the Helmholtz--Kirchhoff  system
\beq\label{pv}
  \dot\bz_i = \sum_{j\ne i}\Gamma_j \bK(\bz_i - \bz_j).
\eeq
We fix $0 < T < \infty$ such that no two vortices in \eqref{pv} collide on $[0,T]$.
By rescaling, we may assume
\beq\label{sep}
  \min_{i\ne j}|\bz_i(t) - \bz_j(t)| \ge 1
  \qquad \text{for all } t \in [0,T].
\eeq
The constants implicit in $\ls$ are independent of $T$ and $\nu$ and may depend
on the circulations.
We write $\ls_T$ when  the constant may also depend on $T$.
\paragraph{Gallay's result.}
We denote the Oseen profile by $G(\bxi) = (4\pi)^{-1}e^{-\frac{|\bxi|^2} 4}$.
In his seminal work~\cite{Ga}, Gallay proved that,
for all sufficiently small $\nu > 0$,
\[
  \norm{\omega(t)-\sum_{i=1}^N\frac{\Gamma_i}{\nu t}
    G\!\pa{\frac{\,\cdot-\bz_i(t)} \sqrtnut}}_{\Lx 1}
  \ls_T \nu t, \qquad 0 < t \le T.
\]

To estimate each vortex profile separately, Gallay introduced self-similar variables
centered at the  regularized vortex trajectories $\bz_i^\nu(t)$,
\[
  \bxi = \frac{\bx - \bz_i^\nu(t)} \sqrtnut, \qquad
  w_i(t,\bx) = \frac 1 {\nu t}W_i(t,\bxi),
\]
and proved that, for some $\beta_0 \in (0,1)$,
\beq\label{ga-est}
  \max_i\|W_i(t,\cdot) - G\|_{L^2_{\bxi}(\R^2,e^{\frac{\beta_0|\bxi|} 4} \dxi)}
  \ls_T \nu t, \qquad 0 < t \le T.
\eeq

In these self-similar variables, \eqref{ns-split} becomes
\[
  t\pt W_i - \LL W_i + \frac{\Gamma_i} \nu(\bK*W_i)\cdot\nabla W_i
  + \frac t \sqrtnut\big(\bU_i(t,\bx) - \dot\bz_i^\nu(t)\big)\cdot\nabla W_i = 0,
\]
where $\bU_i = \sum_{j\ne i}\Gamma_j(\bK*w_j)$.
We use the operators $\LL$ and $\Lambda$ defined in \eqref{lin-op}.
Gallay~\cite{Ga} takes $G$ as a  first approximation to  each $W_i$.
The leading error near $\bz_i^\nu(t)$ is formally
\beq\label{Ga-12}
  \frac{\Gamma_i} \nu\Lambda(W_i - G)
  \sim -t\sum_{j\ne i}\Gamma_j
    \big(D\bK(\bz_i^\nu - \bz_j^\nu)\bxi\big)\cdot\nabla G(\bxi).
\eeq
The strain on the right hand side above excites the second angular Fourier mode.
To balance this strain,  Gallay introduces a perturbation of  order $\nu t$, namely
\[
  W_i - G = \nu t w_i^{\text{app}} + \text{higher order correctors}
\]
Substituting this expansion into \eqref{Ga-12} and dividing by $t$, we formally obtain
\[
  \Gamma_i\Lambda w_i^{\mathrm{app}}
  \sim -\sum_{j\ne i}\Gamma_j
    \big(D\bK(\bz_i^\nu - \bz_j^\nu)\bxi\big)\cdot\nabla G(\bxi).
\]
To see why his argument requires three corrections to establish \eqref{ga-est},
let us look at (\cite{Ga}):
\[
  W_i = W_i^{\mathrm{app}} + \nu t\,\wtd W_i, \qquad
  W_i^{\mathrm{app}} = G + \nu t F_i + (\nu t)^{\frac32}H_i + (\nu t)^2 K_i.
\]
Let $R_i^{\mathrm{app}}$ denote the residual obtained by substituting the approximate
profiles into the rescaled system.
After division by $\nu t$, the equation for $\wtd W_i$ contains the quadratic
term $\Gamma_i t\,(\bK*\wtd W_i)\cdot\nabla\wtd W_i$ and the residual
$R_i^{\mathrm{app}}/(\nu t)$.
Thus the factor $\nu t$ removes the singular coefficient from the quadratic term
but amplifies the residual by a factor of $1/(\nu t)$.
To close the nonlinear energy estimate on any fixed time interval $[0,T]$ before
vortex collision, the residual $R_i^{\mathrm{app}}/(\nu t)$ needs to be small.
He therefore constructs higher-order corrections by inverting $\Lambda$
and its viscous perturbation on individual angular Fourier modes.
This gives $R_i^{\mathrm{app}} = O_T((\nu t)^{\frac32})$,
so the forcing in the equation for $\wtd W_i$ is $O_T(\sqrtnut)$.
To estimate the remainder, Gallay uses the skew-symmetry of $\Lambda$
in $L^2_{\bxi}(\R^2,G^{-1}\dxi)$.
With this weight, the singular term $(\Gamma_i/\nu)\Lambda$ makes no contribution
to the energy estimate since
\[
  \intR e^{\frac{|\bxi|^2} 4}g\,\Lambda g \dxi = 0.
\]
Near the other vortex centers, however, the rescaled transport velocity can
be of order $\frac 1 \nu$.
Gallay therefore uses a time-dependent weight whose radial part equals
$e^{\frac{|\bxi|^2} 4}$ in the core, is constant on an annulus containing the other centers,
and equals $e^{\frac{\beta_0|\bxi|} 4}$  in the far field.
For the related use of similar weights in studying vanishing viscosity limit
of the vortex profiles, we refer the readers
to~\cite{GS,DoG,DG,DD,DT,ZZ,ZZRing,Smooth,Collapse}.
Delicate asymptotic expansions and estimates on the remainder have also been used
to study Prandtl boundary layers and the inviscid limit in domains
with boundary~\cite{SC1,SC2,Ma,GVMM,WWZ,WW,KNVW},
as well as vortex patches~\cite{Sueur,WYZ}.

\paragraph{Our contribution.}
We give a direct proof of Gallay's $O_T(\nu t)$ convergence rate
without constructing an asymptotic expansion of the vorticity.
More precisely, we obtain this rate for each rescaled vortex profile
in the weighted space $L^2_{\bxi}(\R^2,e^{\beta|\bxi|^2}\dxi)$ for some $\beta > 0$.
Instead of computing the deformation of each vortex, we exploit its rapid rotation through an adjoint equation to estimate the second moment directly. The resulting entropy dissipation provides precisely the velocity control needed to propagate Gaussian decay.

Our work is motivated by direct proofs of the inviscid limit under the no-slip
condition in the half-space~\cite{NN} for analytic data, where a sharp bound
on Green function of the Stokes problem for the vorticity was obtained
(see also~\cite{KVW, BNNT,NNExt,NSlip,MR}).
Here, however, the large factor $1/\nu$ in front of $\Lambda$ makes it difficult
to use the same Green function argument.
Instead, we use the equation for $f_i = W_i - G$ together with the adjoint
operator $\Lambda^\star$ to gain an extra factor of $\nu$
in the second moment estimate.
We give more details in Section \ref{ideas}.

\paragraph{Related results.}

Point vortex dynamics has been derived from several other physical
models~\cite{DDMW,DJM,GMS,HLM,Miot09}.
It has also been justified for concentrated vorticity~\cite{Marchioro98,CS}
and in the hydrodynamic limit of the Boltzmann equation~\cite{KN25}.
For a rapidly rotating Lamb--Oseen vortex, enhanced dissipation and axisymmetrization
were established in~\cite{GaED}.
See~\cite{LWZ} for pseudospectral bounds on the linearized operator.
The long-time dynamics of specific configurations of viscous vortices has been
studied in~\cite{DD,DoG,DT,ZZ}.
For the vortex--wave data where vorticity is a sum of a point vortex and a smooth,
compactly supported background vorticity vanishing near the point vortex,
the inviscid limit was established on any fixed finite time interval in~\cite{Smooth},
matching the lifespan of the unique global solution to the vortex--wave
system~\cite{LM,Meyer}.
See also~\cite{GLS,LM21,NNVW} for related results on the vortex--wave system.
Consider three point vortices collapsing self-similarly at $t = T_\star$.
For each fixed $0 < \delta < 1$, the $\Lx 1$ error is $O_\delta(\nu^\delta)$
up to time $t = T_\star-\nu^{1-\delta}$~\cite{Collapse}.
Instability in $L^1$ near collapse was studied in~\cite{Amplification},
and inverse energy transfer in the same regime was established in~\cite{Transfer}.

\section{Main result}

From now on, we rescale each vortex about its center of vorticity $\bX_i(t)$
in place of $\bz_i^\nu(t)$.
For $t > 0$, we set
\beq\label{ctr-def}
  \bX_i(t) = \intR \bx w_i(t,\bx) \dx, \qquad
  \bxi = \frac{\bx - \bX_i(t)} \sqrtnut, \qquad
  W_i(t,\bxi) = \nu t\,w_i(t,\bx).
\eeq
Write $\bX_{ij} = \bX_i - \bX_j$ for $i \ne j$.
By \cite{Ga} and \eqref{ctr-def}, each $W_i$ is a positive probability density
with $\intR \bxi W_i \dxi = \bzero$.

\begin{theorem}
Suppose that $\omega$ solves \eqref{ns} and that the trajectories in \eqref{pv}
satisfy \eqref{sep}.
There exist $\beta,\nu_0 > 0$, depending only on $T$ and the circulations,
such that for $0 < \nu \le \nu_0$ and $0 < t \le T$ the centers and profiles
in \eqref{ctr-def} satisfy
\ba
  \max_{1\le i\le N}|\bX_i(t) - \bz_i(t)| &\ls_T \nu^2 t^3, \label{ctr-est} \\
  \max_{1\le i\le N}\|W_i(t,\cdot) - G\|_{L^2_{\bxi}(\R^2,e^{\beta|\bxi|^2} \dxi)}
  &\ls_T \nu t, \label{w-est} \\
  \norm{\omega(t)-\sum_{i=1}^N\frac{\Gamma_i}{\nu t}
    G\!\pa{\frac{\,\cdot-\bz_i(t)} \sqrtnut}}_{\Lx 1}
  &\ls_T \nu t. \label{l1-est}
\ea
\end{theorem}

\section{Ideas of the proof}\label{ideas}

Throughout the proof, we write $f_i = W_i - G$ and set
\beq\label{mo-def1}
  \brxi = (1 + |\bxi|^2)^{\half}, \qquad
  \MM_k(F) = \intR \brxi^k|F(\bxi)| \dxi.
\eeq
We work on the maximal interval $[0,t_*]$ on which the bootstrap assumptions \eqref{b1}
and \eqref{b2} hold, namely
\[
  \max_i|\bX_i(t) - \bz_i(t)| \le \frac18, \qquad
  \max_i\MM_{16}(W_i(t)) \le 2\MM_{16}(G).
\]
The first bound keeps the vortices separated.
The second gives control of $\MM_8(f_i)$ and will be improved
using uniform Gaussian decay.
For sufficiently small $\nu$, we show that both inequalities remain strict on $[0,t_*]$,
so that $t_* = T$ by continuity.

For each vortex, \eqref{ctr-def} and the triangle inequality give
\beq\label{shift}
  \norm{w_i(t)-\frac 1 {\nu t}
    G\!\pa{\frac{\,\cdot-\bz_i(t)} \sqrtnut}}_{\Lx 1}
  \le \ub{\|f_i(t)\|_{\Lxi 1}}_{\term I}
  + \ub{\|\nabla G\|_{\Lxi 1}
    \frac{|\bX_i(t)-\bz_i(t)|} \sqrtnut}_{\term{II}}.
\eeq
To estimate $\term I$, we use the second moment of $f_i$,
\beq\label{mo-def2}
  E_i(t) = \intR |\bxi|^2 f_i(t,\bxi) \dxi
  = \frac 1 {\nu t}\intR |\bx - \bX_i(t)|^2
    w_i(t,\bx) \dx - 4.
\eeq
The bound $\|f_i\|_{\Lxi 1}^2 \le \frac{E_i} 2$ fails for general $f_i$.
In Lemma~\ref{lem-ent}, we use the divergence-free drift and Dirac initial data
in \eqref{ns-split} to bound the relative entropy by $\frac{E_i} 4$.
To prove \eqref{l1-est}, it therefore suffices to establish \eqref{ctr-est} and
\beq\label{mo-bound1}
  0 \le E_i(t) \ls_T (\nu t)^2, \qquad 0 < t \le T.
\eeq
For \eqref{mo-bound1}, we use the identity from Lemma~\ref{lem-mo}
\beq\label{mo-id}
  (tE_i)' = 2t\intR \bxi\cdot\VV_i f_i \dxi,
\eeq
where $\VV_i$, defined in \eqref{u-def}, is the rescaled external velocity
relative to $\bX_i(t)$.
We now seek estimates uniform in $\nu$ on $(0,t_*]$.
Using the centering of $f_i$ together with \eqref{v-exp} and \eqref{mo8},
we obtain from \eqref{mo-id} only
\[
  |(tE_i)'| \ls t\MM_5(f_i) \ls t\sqrt{E_i}
  \quad \Longrightarrow \quad E_i(t) \ls t^2.
\]
To gain the missing factor $\nu^2$, we write the equation for $f_i$ as
\beq\label{f-eq}
  \Lambda f_i = \frac \nu {\Gamma_i}
    \big(\LL f_i - t\VV_i\cdot\nabla W_i - t\pt f_i\big)
    - (\bK*f_i)\cdot\nabla f_i.
\eeq
Here
\beq\label{lin-op}
  \LL f = \Delta f + \half\Div(\bxi f), \qquad
  \Lambda f = (\bK*G)\cdot\nabla f + (\bK*f)\cdot\nabla G.
\eeq

\paragraph{The adjoint equation method.}
The key observation is that the fast rotation allows us to gain a factor of $\nu$
through the adjoint equation.
More precisely, we seek $q_i$ such that
\[
  2\Lambda^\star q_i \sim -\bxi\cdot\big(\VV_i(t,\bxi) - \VV_i(t,\bzero)\big),
\]
where $\Lambda^\star$ is the formal adjoint of $\Lambda$ in $\Lxi 2$.
Retaining only the time derivative in \eqref{f-eq}, we formally obtain
\[
  \bal
    (tE_i)' &\sim -4t\intR(\Lambda^\star q_i)f_i \dxi
      = -4t\intR q_i\Lambda f_i \dxi
      \sim \nu\pa{\frac{4t^2}{\Gamma_i}\intR q_i\pt f_i \dxi}.
  \eal
\]
This suggests introducing the modulated second moment
\beq\label{mo-mod}
  \EE_i(t) = E_i(t) - \frac{4\nu t}{\Gamma_i}\intR q_i f_i \dxi.
\eeq
Under the bootstrap assumptions, the bound $\EE_i(t) \ls_T (\nu t)^2$ implies
$E_i(t) \ls_T (\nu t)^2$ and hence $\MM_8(f_i(t)) \ls_T \nu t$.

\paragraph{Higher moments and Gaussian decay.}
We need uniform bounds on higher moments of the vortex profiles both to justify
the expansion of $\VV_i$ and to close the bootstrap.
We obtain these bounds by showing that $W_i(t,\bxi) \ls_T e^{-\beta_0|\bxi|^2}$
for some $\beta_0 > 0$.
Inspired by~\cite{Smooth}, where the author used a Gaussian super solution
to bound a corrector in the approximate vortex profile.
In Section~\ref{sup}, we adapt the Gaussian super solution method to interacting
vortices and seek a super solution of the form
\[
  S_i(t,\bx) = \frac A {\nu t}
    \exp\!\pa{B_0+J_i(t)-\frac{\lambda(t)h_i(t,\bx)}{\nu t}}.
\]
We choose $h_i$ to be radial about $\bX_i(t)$ and comparable to $|\bx-\bX_i(t)|^2$.
Near $\bX_j(t)$, $j \ne i$, the velocity induced by the $j$th vortex can
be of order $|\Gamma_j|/\sqrtnut$.
We therefore make $h_i$ constant on a thin annulus centered at $\bX_i(t)$
and passing through $\bX_j(t)$, so that $\bu\cdot\nabla S_i = 0$ in these regions.
Taking $\lambda$ small widens the Gaussian and gives a positive term
outside the vortex core.
We let $\lambda$ decrease in time to cancel the term proportional to $h_i$
in the transport estimate.
In kinetic theory, Gaussian supersolutions have been used to obtain pointwise bounds
for solutions of the Landau equation~\cite{CSS,OW,Sn}.
See also~\cite{CFP,GT,IST} for related comparison arguments.

\paragraph{Using the Fisher information to bound velocities.}
By radial symmetry, $(\bK*G)(\bxi)\cdot\nabla h_i = 0$, but the remaining velocity
$\Gamma_i(\bK*f_i)(\bxi)/\sqrtnut$ can still be large.
The key point is that the bound on $E_i$ already controls the time integral
of the relative Fisher information $\II_i$ through the entropy identity.
In turn, $\|\bK*f_i(t)\|_{\Lxi\infty}^2 \ls \II_i(t)$.
Combining these estimates gives
\[
  \int_0^t\|\bK*f_i(s)\|_{\Lxi\infty}^2\frac{\dd s} s
  \ls \int_0^t\II_i(s)\frac{\dd s} s
  \le \frac14\pa{E_i(t)+\int_0^t E_i(s)\frac{\dd s} s}
  \ls_T (\nu t)^2.
\]
We can therefore absorb the remaining transport by choosing the amplitude correction
\[
  J_i(t)=B_0\pa{\frac{\nu t^3} 3+\frac 1 {\nu^2}\int_0^t
    \|\bK*f_i(s)\|_{\Lxi\infty}^2\frac{\dd s} s}\ls_T B_0t^2.
\]
Comparison with $S_i$ yields uniform Gaussian decay of the vortex profiles.
Together with the bound on $E_i$, this gives the higher moment estimates needed
to close the bootstrap.

\section{Proof of the main theorem}

\paragraph{Bootstrap assumptions.}
Fix $\nu > 0$ with $\nu T \le 1$ and set $\bX_i(0) = \bz_i(0)$ and $W_i(0,\cdot) = G$.
Let $t_* = t_*(\nu)$ be the largest $s \in [0,T]$ such that for all $t \in [0,s]$,
\ba
  \max_i|\bX_i(t) - \bz_i(t)| &\le \frac18,
  \tag{B1} \label{b1} \\
  \max_i\MM_{16}(W_i(t)) &\le 2\MM_{16}(G).
  \tag{B2} \label{b2}
\ea

\subsection{Reduction to the center bound}

To reduce \eqref{l1-est} to the center bound \eqref{ctr-est} and the moment
bound \eqref{mo-bound1}, we estimate the first term in \eqref{shift}.
We denote the relative entropy and Fisher information by
\beq\label{ent-def}
  \HH_i = \intR W_i\log\frac{W_i} G \dxi, \qquad
  \II_i = \intR W_i\abs{\nabla_{\bxi}\log\frac{W_i} G}^2 \dxi.
\eeq
\begin{lemma}\label{lem-ent}
For $0 < t \le T$, we have
\beq\label{ent-mo}
  \HH_i \le \frac{E_i} 4.
\eeq
\end{lemma}
\begin{proof}
We denote by $\bU_i$ the velocity induced by the other vortices and by $\VV_i$
its rescaled form in the frame moving with $\bX_i(t)$.
Thus
\beq\label{u-def}
  \bU_i(t,\bx) = \sum_{j\ne i}\Gamma_j(\bK*w_j)(t,\bx), \qquad
  \VV_i(t,\bxi) = \frac{\bU_i(t,\bx) - \dot\bX_i(t)} \sqrtnut.
\eeq
In the variables \eqref{ctr-def}, equation \eqref{ns-split} becomes
\beq\label{w-eq}
  t\pt W_i +
    \pa{\frac{\Gamma_i} \nu\bK*W_i+t\VV_i}\cdot\nabla W_i
  = \LL W_i.
\eeq
Multiplying \eqref{w-eq} by $\log W_i$ and integrating over $\R^2$, we obtain
\[
  \ub{t\intR \pt W_i\log W_i \dxi}_{\term I}
  + \ub{\intR
    \pa{\frac{\Gamma_i} \nu\bK*W_i+t\VV_i}
    \cdot\nabla W_i\,\log W_i \dxi}_{\term{II}}
  = \ub{\intR (\LL W_i)\log W_i \dxi}_{\term{III}}.
\]
For $\term I$, we use $\pt(W_i\log W_i) = (1+\log W_i)\pt W_i$
and $\log G = -\log(4\pi)-\frac{|\bxi|^2} 4$ to obtain
\[
  \bal
    \term I &= t\frac d {dt}\intR W_i\log W_i \dxi
      - t\frac d {dt}\ub{\intR W_i \dxi}_{=1}
      \us{\eqref{ent-def}} = t\frac d {dt}
      \pa{\HH_i+\intR W_i\log G \dxi} \\
    &= t\frac d {dt}\Bigl(\HH_i - \log(4\pi)
      - \frac14\ub{\intR |\bxi|^2W_i \dxi}
      _{=E_i+4\ \text{by } \eqref{mo-def2}}\Bigr)
      = t \pa{\HH_i-\frac{E_i} 4}'.
  \eal
\]
Now for (II), using the fact that the drift is divergence free, we have
\[
  \term{II} = \intR
    \pa{\frac{\Gamma_i} \nu\bK*W_i+t\VV_i}
    \cdot\nabla(W_i\log W_i - W_i) \dxi = 0.
\]
Using \eqref{lin-op}, $\nabla\log G = -\frac \bxi 2$ and $\Div\bxi = 2$,
we integrate by parts to obtain
\[
  \bal
    \term{III}
    &= -\intR \pa{\nabla W_i+\frac \bxi 2 W_i}
      \cdot\nabla\log W_i \dxi
      = -\intR W_i\nabla\log\frac{W_i} G
      \cdot\pa{\nabla\log\frac{W_i} G-\frac \bxi 2} \dxi \\
    &= -\II_i + \ub{\half\intR \bxi\cdot\nabla W_i \dxi}_{=-1}
      + \frac14\intR |\bxi|^2W_i \dxi \us{\eqref{mo-def2}} = -\II_i + \frac{E_i} 4.
  \eal
\]
Substituting into $\term I+\term{II} = \term{III}$, we obtain
\beq\label{ent-id}
  t\pa{\HH_i-\frac{E_i} 4}' + \II_i = \frac{E_i} 4.
\eeq
The Gaussian logarithmic Sobolev inequality \cite{GW} now gives
\[
  \frac d {dt}\sqb{t\pa{\frac{E_i} 4-\HH_i}}
  \us{\eqref{ent-id}} = \II_i - \HH_i \ge 0.
\]
It follows that
\beq\label{ent-lim}
  t\pa{\frac{E_i(t)} 4-\HH_i(t)}
  \ge \lim_{s\to0^+}s\pa{\frac{E_i(s)} 4-\HH_i(s)}.
\eeq
Using the rough bound~\cite{Ga}
\mbox{$w_i(t,\bx) \le \frac{C_\nu}{\nu t}
  \exp\!\bigl(-\frac{|\bx-\bz_i(0)|^2}{5\nu t}\bigr)$}
and \eqref{ctr-def}, we obtain $|E_i| \le C_\nu$
and \mbox{$0 \le \HH_i \le \log(4\pi C_\nu)+1+\frac{E_i} 4$}.
Thus the limit on the right of \eqref{ent-lim} is zero, proving~\eqref{ent-mo}.
\end{proof}

\begin{lemma}
Recall that $f_i = W_i - G$.
For $0 < t \le T$ and $k \ge 0$, we have
\ba
  \|f_i\|_{\Lxi 1}^2
  &\le \frac{E_i} 2, \label{l1-mo} \\
  \|\sqrt{W_i} - \sqrt G\|_{\Lxi 2}^2
  &\le \HH_i, \label{sqrt-est} \\
  \MM_k(f_i) &\le \pa{\frac{E_i \MM_{2k}(W_i+G)} 2}^{\half},
  \label{mo-wt}
\ea
where $\MM_k$ is defined in \eqref{mo-def1}.
\end{lemma}

\begin{proof}
Using the Csisz\'ar--Kullback inequality $\|f_i\|_{\Lxi 1}^2 \le 2\HH_i$
and \eqref{ent-mo}, we have \eqref{l1-mo}.
To prove \eqref{sqrt-est}, we use $\intR W_i \dxi = \intR G \dxi = 1$ to write
\[
  \textstyle
  \|\sqrt{W_i} - \sqrt G\|_{\Lxi 2}^2
  = \intR (W_i + G - 2\sqrt{W_iG}) \dxi
  = 2\intR W_i\pa{1-\sqrt{\frac G {W_i}}} \dxi.
\]
Applying $1-s \le -\log s$ with $s = \sqrt{\frac G {W_i}} > 0$, we obtain
\[
  2W_i\pa{1-\sqrt{\frac G {W_i}}}
  \le -2W_i\log\sqrt{\frac G {W_i}}
  = W_i\log\frac{W_i} G.
\]
Integrating both sides over $\R^2$ gives \eqref{sqrt-est}.
For \eqref{mo-wt}, we write $|f_i| = |\sqrt{W_i}-\sqrt G|(\sqrt{W_i}+\sqrt G)$.

Using Cauchy--Schwarz, \eqref{sqrt-est}, \eqref{ent-mo}
and $(\sqrt{W_i}+\sqrt G)^2 \le 2(W_i+G)$, we obtain
\bas
  \MM_k(f_i)^2
  &=\pa{\intR |\sqrt{W_i}-\sqrt G|\,
    \brxi^k(\sqrt{W_i}+\sqrt G) \dxi}^2 \\
  &\le \ub{\|\sqrt{W_i} - \sqrt G\|_{\Lxi 2}^2}
    _{\le\frac{E_i} 4}
    \ub{\intR \brxi^{2k}(\sqrt{W_i}+\sqrt G)^2 \dxi}
    _{\le 2\MM_{2k}(W_i+G)}
    \le \frac{E_i} 2\MM_{2k}(W_i + G).
\eas
This completes the proof.
\end{proof}

\begin{lemma}\label{lem-mo}
For $0 < t \le T$, the second moment of $f_i$ and the center
of vorticity $\bX_i$ satisfy
\ba
  (tE_i)' &= 2t\intR \bxi\cdot\VV_i f_i \dxi,
  \label{mo-eq} \\
  \dot\bX_i &= \intR \bU_i w_i \dx
    = \sum_{j\ne i}\Gamma_j\iintR
    \bK\big(\bX_{ij} + \sqrtnut(\bxi - \by)\big)
    W_i(\bxi)W_j(\by) \dxi \dy.
  \label{ctr-eq}
\ea
\end{lemma}

\begin{proof}
We first prove \eqref{mo-eq}.
Multiplying both sides of \eqref{w-eq} by $|\bxi|^2$ and integrating
over $\R^2$, we obtain
\[
  \ub{t\intR |\bxi|^2\pt W_i \dxi}_{\term I}
  + \ub{\frac{\Gamma_i} \nu\intR |\bxi|^2
    (\bK*W_i)\cdot\nabla W_i \dxi}_{\term{II}}
    + \ub{t\intR |\bxi|^2\VV_i\cdot\nabla W_i \dxi}_{\term{III}}
  = \ub{\intR |\bxi|^2\LL W_i \dxi}_{\term{IV}}.
\]
By \eqref{mo-def2}, we have
\[
  \term I = t\frac d {dt}\intR |\bxi|^2W_i \dxi
  = t\frac d {dt}(E_i + 4) = tE_i'.
\]
Integration by parts gives
\[
  \bal
    \term{II}
    &= -\frac{2\Gamma_i} \nu\intR \bxi\cdot(\bK*W_i)W_i \dxi
      = -\frac{2\Gamma_i} \nu\iintR
      \bxi\cdot\bK(\bxi - \by)W_i(\bxi)W_i(\by) \dxi \dy \\
    &= \frac{2\Gamma_i} \nu\iintR
      \by\cdot\bK(\bxi - \by)W_i(\bxi)W_i(\by) \dxi \dy,
  \eal
\]
where we interchanged $\bxi$ and $\by$ and used $\bK(\by-\bxi) = -\bK(\bxi-\by)$
in the last equality.
Averaging the two expressions above, we get
\[
  \term{II} = -\frac{\Gamma_i} \nu\iintR
    \ub{(\bxi-\by)\cdot\bK(\bxi-\by)}_{=0}
    W_i(\bxi)W_i(\by) \dxi \dy = 0.
\]
Using $\Div\VV_i = 0$, $W_i = f_i+G$ and $\bxi G = -2\nabla G$, we obtain
\[
  \term{III} = -2t\intR \bxi\cdot\VV_i W_i \dxi
  = -2t\intR \bxi\cdot\VV_i f_i \dxi
  + 4t\ub{\intR \VV_i\cdot\nabla G \dxi}
    _{=-\intR G\Div\VV_i \dxi=0}.
\]
Using \eqref{lin-op} and integrating by parts, we obtain
\[
  \term{IV}=\intR \pa{\Delta|\bxi|^2
  - \half\bxi\cdot\nabla|\bxi|^2}W_i \dxi
  = \intR (4 - |\bxi|^2)W_i \dxi
  \us{\eqref{mo-def2}} = -E_i.
\]
Combining the four identities, we obtain
\[
  (tE_i)' = tE_i' + E_i = 2t\intR \bxi\cdot\VV_i f_i \dxi.
\]

We now prove \eqref{ctr-eq}.
A direct calculation using \eqref{ns-split} and $\Div\bu = 0$ gives
\[
  \dot\bX_i = \frac d {dt}\intR \bx w_i \dx
  = \intR \bu w_i \dx = \intR \bU_i w_i \dx,
\]
where we used that $\bK$ is odd.
Rescaling $w_i$ and $w_j$ about their respective centers as in \eqref{ctr-def}
gives the second equality in \eqref{ctr-eq}.
\end{proof}

\subsection{Expansion of \texorpdfstring{$\VV_i$}{Vᵢ}}

\begin{lemma}\label{lem-k}
Fix $\rho_0 > 0$ and a point $\bz \in \R^2$ with $|\bz| \ge \rho_0$.
Let $F \in \Lxi 1\cap \Lxi\infty$ with $\MM_8(F) < \infty$.
For $\nu,t > 0$ and $\bxi \in \R^2$, we set
\[
  \bh = \bh(t,\bxi,\by) = \sqrtnut\,(\bxi - \by).
\]
Then
\beq\label{k-exp}
  \bal
    &\intR \bK(\bz+\bh)F(\by) \dy=\pa{\bK(\bz)+\sqrtnut\,D\bK(\bz)\bxi
      + \frac{\nu t} 2 D^2\bK(\bz)[\bxi,\bxi]}
      \intR F(\by) \dy \\
    &\qquad -\sqrtnut\,D\bK(\bz)\intR \by F(\by) \dy
      - \nu t\,D^2\bK(\bz)\sqb{\bxi,\intR \by F(\by) \dy} \\
    &\qquad + \frac{\nu t} 2\intR D^2\bK(\bz)[\by,\by]
      F(\by) \dy + \bR_F(t,\bz,\bxi),
  \eal
\eeq
where the remainder satisfies
\beq\label{k-rem}
  |\bR_F(t,\bz,\bxi)|
  \ls \frac{(\nu t)^{\frac32}}{\rho_0^4}
    \|F\|_{\Lxi\infty}^{\half}
    \pa{|\bxi|^4\|F\|_{\Lxi 1}^{\half}+\MM_8(F)^{\half}}.
\eeq
\end{lemma}

\begin{proof}
Using the symmetry of $D^2\bK(\bz)$ and substituting $\bh = \sqrtnut(\bxi-\by)$
in the Taylor polynomial, we obtain \eqref{k-exp} with
\[
  \bR_F(t,\bz,\bxi) = \intR
    \sqb{\bK(\bz+\bh)-\bK(\bz)
    - D\bK(\bz)\bh
    - \half D^2\bK(\bz)[\bh,\bh]}F(\by) \dy.
\]
We write the integral as a sum over $|\bh| \le \frac{\rho_0} 2$
and $|\bh| > \frac{\rho_0} 2$.
The triangle inequality gives
\[
  \bal
    &|\bR_F(t,\bz,\bxi)|
      \ls \ub{\int_{|\bh|\le\frac{\rho_0} 2}
      \abs{\bK(\bz+\bh)-\bK(\bz)
      - D\bK(\bz)\bh
      - \half D^2\bK(\bz)[\bh,\bh]}
      |F(\by)| \dy}_{\term I} \\
    &\qquad + \ub{\int_{|\bh|>\frac{\rho_0} 2}
      \big|\bK(\bz) + D\bK(\bz)\bh
      + \half D^2\bK(\bz)[\bh,\bh]\big|
      |F(\by)| \dy}_{\term{II}}
      + \ub{\int_{|\bh|>\frac{\rho_0} 2}
      |\bK(\bz+\bh)|\,|F(\by)| \dy}_{\term{III}}.
  \eal
\]
In $\term I$, we have $|\bh| \le \frac{\rho_0} 2$, so
\beq\label{k-seg}
  |\bz + s\bh| \ge |\bz| - s|\bh| \ge \frac{\rho_0} 2
  \qquad \text{for all }0 \le s \le 1.
\eeq
Taylor's formula and $|D^3\bK(\bx)| \ls |\bx|^{-4}$ give
\[
  \term I \ls \int_{|\bh|\le\frac{\rho_0} 2}\int_0^1
    (1 - s)^2\big|D^3\bK(\bz + s\bh)[\bh,\bh,\bh]\big|
    \dd s\,|F(\by)| \dy
  \us{\eqref{k-seg}} \ls
    \frac{(\nu t)^{\frac32}}{\rho_0^4}
    \intR |\bxi - \by|^3|F(\by)| \dy.
\]
For any $R > 0$, we write
\[
  \intR |\bxi - \by|^3|F(\by)| \dy = \int_{|\bxi-\by|\le R}|\bxi - \by|^3|F(\by)| \dy
  + \int_{|\bxi-\by|>R}|\bxi - \by|^3|F(\by)| \dy.
\]
On $|\bxi-\by| > R$, we have $|\bxi-\by|^3 \le \frac{|\bxi-\by|^8}{R^5}$.
Using \eqref{mo-def1}, we obtain
\[
  \bal
    \intR |\bxi - \by|^3|F(\by)| \dy
    &\ls \|F\|_{\Lxi\infty}
      \int_{|\bxi-\by|\le R}|\bxi - \by|^3 \dy
      + \frac 1 {R^5}\int_{|\bxi-\by|>R}|\bxi - \by|^8|F(\by)| \dy \\
    &\ls R^5\|F\|_{\Lxi\infty}
      + \frac 1 {R^5}\pa{|\bxi|^8\|F\|_{\Lxi 1}+\MM_8(F)}.
  \eal
\]
Taking the infimum over $R > 0$, we obtain
\[
  \term I \ls \frac{(\nu t)^{\frac32}}{\rho_0^4}
    \|F\|_{\Lxi\infty}^{\half}
    \pa{|\bxi|^4\|F\|_{\Lxi 1}^{\half}+\MM_8(F)^{\half}}.
\]
For $\term{II}$, we have
\[
  \term{II} \ls \int_{|\bh|>\frac{\rho_0} 2}
    \Biggl(
    \ub{|\bK(\bz)|}_{\displaystyle\ls\frac 1 {\rho_0}}
    + \ub{|D\bK(\bz)\bh|}_{\displaystyle\ls\frac{|\bh|}{\rho_0^2}}
    + \ub{|D^2\bK(\bz)[\bh,\bh]|}
    _{\displaystyle\ls\frac{|\bh|^2}{\rho_0^3}}
    \Biggr)|F(\by)| \dy,
\]
where we used $|D^k\bK(\bz)| \ls |\bz|^{-1-k}$ for $k = 0,1,2$ and $|\bz| \ge \rho_0$.
On the domain of integration, $\rho_0 < 2|\bh|$, so
\[
  \frac 1 {\rho_0} + \frac{|\bh|}{\rho_0^2} + \frac{|\bh|^2}{\rho_0^3}
  \ls \frac{|\bh|^3}{\rho_0^4}.
\]
Hence we get
\[
  \term{II} \ls \frac 1 {\rho_0^4}\int_{|\bh|>\frac{\rho_0} 2}
    \ub{|\bh|^3}_{=(\nu t)^{\frac32}|\bxi-\by|^3}
    |F(\by)| \dy \ls \frac{(\nu t)^{\frac32}}{\rho_0^4}
    \intR |\bxi - \by|^3|F(\by)| \dy.
\]
The estimate for the third moment used in $\term I$ now gives
\[
  \term{II} \ls \frac{(\nu t)^{\frac32}}{\rho_0^4}
    \|F\|_{\Lxi\infty}^{\half}
    \pa{|\bxi|^4\|F\|_{\Lxi 1}^{\half}+\MM_8(F)^{\half}}.
\]
For $\term{III}$, we use $|\bK(\bx)| = \frac 1 {2\pi|\bx|}$ to write
\[
  \bal
    \term{III}
    &= \int_{|\bh|>\frac{\rho_0} 2}
      \frac{|F(\by)|}{2\pi|\bz+\sqrtnut\,(\bxi-\by)|} \dy = \int_{|\bh|>\frac{\rho_0} 2}
      \frac{|F(\by)|}{2\pi\sqrtnut\abs{\bxi+\frac \bz \sqrtnut-\by}} \dy \\
    &= \frac 1 \sqrtnut\intR
      \abs{\bK\!\pa{\bxi+\frac \bz \sqrtnut-\by}}
      \mathbf 1_{\{|\bh(t,\bxi,\by)|>\frac{\rho_0} 2\}}|F(\by)| \dy \\
    &= \frac 1 \sqrtnut
      \sqb{\pa{\mathbf 1_{\{\sqrtnut\,|\cdot|>\frac{\rho_0} 2\}}
      \abs{\bK\!\pa{\cdot+\frac \bz \sqrtnut}}}
      *_{\bxi}|F|}(\bxi).
  \eal
\]
For fixed $\bxi$, we can also write
\[
  \term{III} = \frac 1 \sqrtnut
    \sqb{|\bK|*
    \pa{\mathbf 1_{\{|\bh(t,\bxi,\cdot)|>\frac{\rho_0} 2\}}|F|}}
    \pa{\bxi+\frac \bz \sqrtnut}.
\]
Now we use the Biot--Savart estimate~\cite{GW02}
\beq\label{bs-est}
  \bigl\|\,|\bK|*|F|\,\bigr\|_{\Lxi\infty}
  \ls \|F\|_{\Lxi 1}^{\half}
    \|F\|_{\Lxi\infty}^{\half}.
\eeq
Applying \eqref{bs-est} to $\by \mapsto \mathbf 1_{\{|\bh(t,\bxi,\by)|>\frac{\rho_0} 2\}}F(\by)$, we obtain
\[
  \bal
    &\term{III}
      \ls \frac 1 \sqrtnut\|F\|_{\Lxi\infty}^{\half}
      \Biggl(\intR
      \ub{\mathbf 1_{\{|\bh(t,\bxi,\by)|>\frac{\rho_0} 2\}}}
      _{\displaystyle\ls\frac{(\nu t)^4}{\rho_0^8}|\bxi-\by|^8}
      |F(\by)| \dy\Biggr)^{\half} \\
    &\ls \frac{(\nu t)^{\frac32}}{\rho_0^4}\|F\|_{\Lxi\infty}^{\half}
      \pa{\intR |\bxi-\by|^8|F(\by)| \dy}^{\half}
      \ls \frac{(\nu t)^{\frac32}}{\rho_0^4}
      \|F\|_{\Lxi\infty}^{\half}
      \pa{|\bxi|^4\|F\|_{\Lxi 1}^{\half}+\MM_8(F)^{\half}}.
  \eal
\]
Adding the three estimates gives \eqref{k-rem}.
\end{proof}

To expand $\VV_i$ about $\bxi = \bzero$, we set
\beq\label{p-def}
  \bP_{1,i}(t,\bxi) = \sum_{j\ne i}\Gamma_j
    D\bK(\bX_{ij}(t))\bxi, \qquad
  \bP_{2,i}(t,\bxi) = \half\sum_{j\ne i}\Gamma_j
    D^2\bK(\bX_{ij}(t))[\bxi,\bxi].
\eeq

\begin{lemma}\label{lem-v}
Fix $t \in (0,T]$ and assume $|\bX_{ij}(t)| \ge \frac34$ for all $i \ne j$.
Then for all $\bxi \in \R^2$ we have
\beq\label{v-exp}
  \VV_i(t,\bxi) = \VV_i(t,\bzero) + \bP_{1,i}(\bxi)
  + \sqrtnut\bP_{2,i}(\bxi) + \nu t\bR_i(\bxi), \quad
  |\bR_i(\bxi)| \ls \brxi^4 + \max_{j\ne i}\MM_8(W_j)^{\half},
\eeq
\beq\label{v-zero}
  |\VV_i(t,\bzero)|
  \ls \sqrtnut\max_j\Big(\MM_2(W_j) + \sqrtnut\,\MM_8(W_j)^{\half}\Big).
\eeq
The center velocities satisfy
\beq\label{ctr-vel1}
  \abs{\dot\bX_i(t)-\sum_{j\ne i}\Gamma_j\bK(\bX_{ij}(t))}
  \ls \nu t\max_j\Big(\MM_2(W_j) + \sqrtnut\,\MM_8(W_j)^{\half}\Big).
\eeq
\end{lemma}

\begin{proof}
Fix $i \in \{1,\ldots,N\}$ and set $\bx = \bX_i(t)+\sqrtnut\,\bxi$.
To prove \eqref{v-exp}, we write
\beq\label{v-diff}
  \VV_i(t,\bxi) - \VV_i(t,\bzero)
  \us{\eqref{u-def}} =
    \frac{\bU_i(t,\bx)-\bU_i(t,\bX_i)} \sqrtnut
  = \sum_{j\ne i}\frac{\Gamma_j} \sqrtnut
    \big[(\bK*w_j)(t,\bx) - (\bK*w_j)(t,\bX_i)\big].
\eeq
For $j \ne i$, we have
\[
  (\bK*w_j)(t,\bx)
  = \ub{\intR \bK(\bx-\bx')w_j(t,\bx') \dx'}
    _{\bx'=\bX_j(t)+\sqrtnut\,\by,\quad \dx'=\nu t\,\dy}
  \us{\eqref{ctr-def}} =
    \intR \bK\big(\ub{\bX_{ij}}_{=\bX_i-\bX_j}
    + \sqrtnut\,(\bxi - \by)\big)
    \ub{W_j(t,\by)}_{=\nu t\,w_j(t,\bx')} \dy.
\]
Since $|\bX_{ij}| \ge \frac34$, we apply Lemma~\ref{lem-k} with $\bz = \bX_{ij}$,
$\rho_0 = \frac34$ and $F = W_j(t,\cdot)$ to obtain
\beq\label{kw-exp}
  \bal
    &(\bK*w_j)(t,\bx)
      \us{\eqref{k-exp}} =
      \pa{\bK(\bX_{ij})+\sqrtnut\,D\bK(\bX_{ij})\bxi
      + \frac{\nu t} 2 D^2\bK(\bX_{ij})[\bxi,\bxi]}
      \ub{\intR W_j(t,\by) \dy}_{=1} \\
    &\qquad -\sqrtnut\,D\bK(\bX_{ij})
      \ub{\intR \by W_j(t,\by) \dy}
      _{=\bzero\ \text{by }\eqref{ctr-def}}
      - \nu t\,D^2\bK(\bX_{ij})\Biggl[\bxi,
      \ub{\intR \by W_j(t,\by) \dy}_{=\bzero}
      \Biggr] \\
    &\qquad + \frac{\nu t} 2\intR D^2\bK(\bX_{ij})[\by,\by]
      W_j(t,\by) \dy + \bR_{W_j}(t,\bX_{ij},\bxi).
  \eal
\eeq
Setting $\bxi = \bzero$ in \eqref{kw-exp}, we obtain
\beq\label{kw-ctr}
  (\bK*w_j)(t,\bX_i)
  = \bK(\bX_{ij})
  + \frac{\nu t} 2\intR D^2\bK(\bX_{ij})[\by,\by]
    W_j(t,\by) \dy + \bR_{W_j}(t,\bX_{ij},\bzero).
\eeq
Subtracting \eqref{kw-ctr} from \eqref{kw-exp}, we obtain
\beq\label{kw-diff}
  \bal
    (\bK*w_j)(t,\bx) - (\bK*w_j)(t,\bX_i) &= \sqrtnut\,D\bK(\bX_{ij})\bxi
      + \frac{\nu t} 2 D^2\bK(\bX_{ij})[\bxi,\bxi] \\
    &\qquad + \bR_{W_j}(t,\bX_{ij},\bxi) - \bR_{W_j}(t,\bX_{ij},\bzero).
  \eal
\eeq
Multiplying both sides of \eqref{kw-diff} by $\frac{\Gamma_j} \sqrtnut$, we obtain
\beq\label{kw-sc}
  \bal
    &\frac{\Gamma_j} \sqrtnut
      \big[(\bK*w_j)(t,\bx) - (\bK*w_j)(t,\bX_i)\big] = \Gamma_j D\bK(\bX_{ij})\bxi
      + \frac \sqrtnut 2\Gamma_j D^2\bK(\bX_{ij})[\bxi,\bxi] \\
    &\qquad + \frac{\Gamma_j} \sqrtnut
      \big[\bR_{W_j}(t,\bX_{ij},\bxi) - \bR_{W_j}(t,\bX_{ij},\bzero)\big].
  \eal
\eeq
Summing \eqref{kw-sc} over $j \ne i$ and using \eqref{v-diff}
and \eqref{p-def}, we obtain
\[
  \bal
    &\VV_i(t,\bxi) - \VV_i(t,\bzero) = \ub{\sum_{j\ne i}\Gamma_j D\bK(\bX_{ij})\bxi}
      _{=\bP_{1,i}(t,\bxi)}
      + \sqrtnut\,\ub{\half\sum_{j\ne i}
      \Gamma_j D^2\bK(\bX_{ij})[\bxi,\bxi]}_{=\bP_{2,i}(t,\bxi)} \\
    &\qquad + \nu t\,\ub{\frac 1 {(\nu t)^{\frac32}}
      \sum_{j\ne i}\Gamma_j\big[\bR_{W_j}(t,\bX_{ij},\bxi)
      - \bR_{W_j}(t,\bX_{ij},\bzero)\big]}_{=\bR_i(\bxi)}.
  \eal
\]
Since $\|W_j(t)\|_{\Lxi 1} = 1$, applying \eqref{k-rem} at $\bxi$ and $\bzero$
with $\rho_0 = \frac34$ gives
\[
  |\bR_i(\bxi)|
  \ls \max_{j\ne i}
    \frac{|\bR_{W_j}(t,\bX_{ij},\bxi)|
    + |\bR_{W_j}(t,\bX_{ij},\bzero)|}
    {(\nu t)^{\frac32}}
  \ls \max_{j\ne i}\Big[
    \|W_j(t)\|_{\Lxi\infty}^{\half}
    \big(|\bxi|^4 + \MM_8(W_j)^{\half}\big)\Big].
\]
Applying the smoothing~\cite{GW}, we obtain
\beq\label{w-inf}
  \|W_j(t)\|_{\Lxi\infty}
  = \nu t\,\|w_j(t)\|_{\Lx\infty}
  \ls 1, \qquad 0 < t \le T.
\eeq
Substituting \eqref{w-inf} into the preceding bound gives
\[
  |\bR_i(\bxi)|
  \ls \brxi^4 + \max_{j\ne i}\MM_8(W_j)^{\half}.
\]

To prove \eqref{v-zero}, we integrate \eqref{v-exp} against $W_i$ and use
$\intR W_i \dxi = 1$ to obtain
\[
  \VV_i(t,\bzero)
  = \intR \VV_i W_i \dxi - \intR \bP_{1,i}W_i \dxi
  - \sqrtnut\intR \bP_{2,i}W_i \dxi
  - \nu t\intR \bR_i W_i \dxi.
\]
The first two integrals vanish since
\[
  \bal
    \intR \VV_i W_i \dxi
    &\us{\eqref{u-def}} =
      \frac 1 \sqrtnut\pa{\intR \bU_i w_i \dx
      - \dot\bX_i}
      \us{\eqref{ctr-eq}} = \bzero, \\
    \intR \bP_{1,i}W_i \dxi
    &\us{\eqref{p-def}} = \sum_{j\ne i}\Gamma_j D\bK(\bX_{ij})
      \ub{\intR \bxi W_i \dxi}_{=\bzero\ \text{by }\eqref{ctr-def}}
      = \bzero.
  \eal
\]
It follows that
\[
  |\VV_i(t,\bzero)|
  \le \ub{\sqrtnut\intR |\bP_{2,i}|W_i \dxi}_{\term I}
  + \ub{\nu t\intR |\bR_i|W_i \dxi}_{\term{II}}.
\]
For $\term I$, we use $|\bX_{ij}| \ge \frac34$ in \eqref{p-def} to obtain
\[
  |\bP_{2,i}(\bxi)| \le \half\sum_{j\ne i}|\Gamma_j|
    \ub{|D^2\bK(\bX_{ij})|}_{\ls|\bX_{ij}|^{-3}\ls1}
    |\bxi|^2 \ls |\bxi|^2, \quad
  \text{so} \quad \term I \ls \sqrtnut\intR |\bxi|^2W_i \dxi
  \us{\eqref{mo-def1}} \le \sqrtnut\,\MM_2(W_i).
\]
For $\term{II}$, the remainder bound in \eqref{v-exp} gives
\[
  \term{II} \ls \nu t\intR
    \pa{\brxi^4+\max_{j\ne i}\MM_8(W_j)^{\half}}W_i \dxi
  = \nu t\pa{\MM_4(W_i)+\max_{j\ne i}\MM_8(W_j)^{\half}}.
\]
By Cauchy--Schwarz,
\[
  \MM_4(W_i) \le \MM_8(W_i)^{\half}
    \pa{\intR W_i \dxi}^{\half}
  = \MM_8(W_i)^{\half},
  \;\text{so}\;
    \term{II} \ls \nu t\max_j\MM_8(W_j)^{\half}.
\]
Combining the bounds for $\term I$ and $\term{II}$ gives \eqref{v-zero}.

To prove \eqref{ctr-vel1}, we write
\[
  \dot\bX_i - \sum_{j\ne i}\Gamma_j\bK(\bX_{ij})
  = \ub{\dot\bX_i-\bU_i(t,\bX_i)}_{\term I}
  + \ub{\sum_{j\ne i}\Gamma_j
    \big[(\bK*w_j)(t,\bX_i)-\bK(\bX_{ij})\big]}_{\term{II}}.
\]
Evaluating \eqref{u-def} at $\bxi = \bzero$, we obtain
\[
  |\term I| = \sqrtnut\,|\VV_i(t,\bzero)|
  \us{\eqref{v-zero}} \ls \nu t\max_j
    \Big(\MM_2(W_j) + \sqrtnut\,\MM_8(W_j)^{\half}\Big).
\]
For $\term{II}$, we use \eqref{kw-ctr} to write
\[
  \term{II}=\sum_{j\ne i}\Gamma_j\sqb{
    \frac{\nu t} 2\intR D^2\bK(\bX_{ij})[\by,\by]
    W_j(\by) \dy+\bR_{W_j}(t,\bX_{ij},\bzero)}.
\]
At $\bxi = \bzero$, the remainder satisfies
\[
  |\bR_{W_j}(t,\bX_{ij},\bzero)|
  \us{\eqref{k-rem}} \ls (\nu t)^{\frac32}
    \|W_j\|_{\Lxi\infty}^{\half}\MM_8(W_j)^{\half}
  \us{\eqref{w-inf}} \ls (\nu t)^{\frac32}\MM_8(W_j)^{\half}.
\]
Combining this estimate with $|D^2\bK(\bX_{ij})| \ls 1$, we obtain
\[
  |\term{II}| \ls \sum_{j\ne i}|\Gamma_j|\Bigg(
    \nu t\ub{\intR |\by|^2W_j \dy}_{\le\MM_2(W_j)}
    + (\nu t)^{\frac32}\MM_8(W_j)^{\half}\Bigg)
  \ls \nu t\max_{j\ne i}
    \Big(\MM_2(W_j) + \sqrtnut\,\MM_8(W_j)^{\half}\Big).
\]
Adding the two estimates gives \eqref{ctr-vel1}.
\end{proof}

\subsection{Starting the bootstrap}\label{boot}

We show that \eqref{b1} and \eqref{b2} hold on $[0,t_\nu]$ for some $t_\nu \in (0,T]$.
For \eqref{b1}, we use \eqref{ctr-def} to write
\[
  |\bX_i(t) - \bz_i(t)|
  \le \ub{\intR |\bx-\bz_i(0)|w_i(t,\bx) \dx}_{\term I}
  + \ub{\int_0^t|\dot\bz_i(s)|\dd s}_{\term{II}}.
\]
The Gaussian bound for $w_i$ in the proof of Lemma~\ref{lem-ent} and \eqref{sep} give
\[
  \term I \le \frac{C_\nu}{\nu t}\intR |\bx - \bz_i(0)|
    e^{-\frac{|\bx-\bz_i(0)|^2}{5\nu t}} \dx
  \le C_\nu\sqrtnut, \qquad
  \term{II} \us{\eqref{pv}} \le
    \sum_{j\ne i}\frac{|\Gamma_j|}{2\pi}\int_0^t
    \frac{\dd s}{|\bz_i(s)-\bz_j(s)|} \ls t.
\]
Thus $\max_i|\bX_i(t)-\bz_i(t)| \le C_\nu\sqrtnut+Ct < \frac18$ for small $t > 0$.
Whenever \eqref{b1} holds, we have
\[
  |\bX_{ij}(t)| \ge |\bz_i(t) - \bz_j(t)|
  - 2\max_k|\bX_k(t) - \bz_k(t)|
  \us{\eqref{sep}} \ge 1 - \frac14 = \frac34
  \qquad \text{for }i \ne j.
\]

For \eqref{b2}, it suffices to show that $\MM_{16}(f_i(t)) \to 0$ as $t \to 0^+$.
Using \eqref{ctr-def} and the bound for $\term I$ above,
we deduce from the Gaussian bound for $w_i$
that $W_i(t,\bxi) \le C_\nu\exp\!\bigl(-\frac{|\bxi|^2}{10}\bigr)$.
Hence
\[
  \MM_{32}(W_i(t) + G) \le C_\nu\intR \brxi^{32}
    e^{-\frac{|\bxi|^2}{10}} \dxi \le C_\nu.
\]
In particular, $\MM_8(W_j(t)) \le C_\nu$.
Using \eqref{p-def}, Lemma~\ref{lem-v} and $\nu t \le 1$, we obtain
\[
  |\VV_i(t,\bxi)|
  \le \ub{|\VV_i(t,\bzero)|}_{\le C_\nu\sqrtnut}
  + \ub{|\bP_{1,i}(\bxi)|}_{\ls|\bxi|}
  + \sqrtnut\,\ub{|\bP_{2,i}(\bxi)|}_{\ls|\bxi|^2}
  + \nu t\ub{|\bR_i(\bxi)|}_{\le C_\nu\brxi^4}
  \le C_\nu\brxi^4.
\]
Since $|f_i| \le W_i+G$, we have
\[
  |(tE_i)'| \us{\eqref{mo-eq}} =
    2t\abs{\intR \bxi\cdot\VV_i f_i \dxi}
  \le C_\nu t\ub{\MM_5(f_i)}_{\le\MM_{32}(W_i+G)}
  \le C_\nu t.
\]
By \eqref{mo-def2}, $|E_i(s)| \le \MM_2(f_i(s)) \le C_\nu$,
so $sE_i(s) \to 0$ as $s \to 0^+$.
Integrating the inequality $\abs{\frac d {ds}(sE_i(s))} \le C_\nu s$ from $0$
to $t$ and dividing by $t$, we obtain
\[
  0 \us{\eqref{l1-mo}} \le E_i(t)
  = \frac 1 t\int_0^t\frac d {ds}\big(sE_i(s)\big) \dd s
  \le \frac{C_\nu} t\int_0^t s \dd s = \frac{C_\nu t} 2.
\]
Applying \eqref{mo-wt} with $k = 16$ gives
\[
  \MM_{16}(f_i(t)) \le
    \pa{\frac{E_i(t)\MM_{32}(W_i(t)+G)} 2}^{\half}
  \le C_\nu\sqrt t \longrightarrow 0 \qquad \text{as }t \to 0^+.
\]
Hence, for all sufficiently small $t > 0$,
\[
  \max_i\MM_{16}(W_i(t))
  \le \MM_{16}(G) + \max_i\MM_{16}(f_i(t))
  \le \MM_{16}(G) + C_\nu\sqrt t < 2\MM_{16}(G).
\]
Thus $t_*(\nu) \ge t_\nu > 0$.

\subsection{Construction of \texorpdfstring{$q_i$}{qᵢ}}

For $0 < t \le t_*(\nu)$, Lemma~\ref{lem-v} and the bounds \eqref{sep}, \eqref{b1}
and \eqref{b2} give
\[
  \VV_i(t,\bxi) = \VV_i(t,\bzero) + \bP_{1,i}(\bxi)
  + \sqrtnut\,\bP_{2,i}(\bxi) + \nu t\,\bR_i(\bxi),
  \qquad |\bR_i(\bxi)| \ls \brxi^4.
\]
Since $\intR \bxi f_i \dxi = \bzero$, this expansion and \eqref{mo-eq} yield
\[
  (tE_i)' = 2t\intR \bxi\cdot\VV_i f_i \dxi
  = 2t\intR \big(H_{2,i} + \sqrtnut\,H_{3,i}
  + \nu t\,\bxi\cdot\bR_i\big)f_i \dxi,
\]
where $H_{m,i} = \bxi\cdot\bP_{m-1,i}$ for $m = 2,3$.
Multiplying \eqref{mo-mod} by $t$ and differentiating gives
\[
  (t\EE_i)' = (tE_i)' - \frac{4\nu}{\Gamma_i}\intR\pt(t^2q_i)f_i \dxi
  - \frac{4\nu t^2}{\Gamma_i}\intR q_i\pt f_i \dxi.
\]
Substituting the identity for $(tE_i)'$ above and using \eqref{f-eq}
and $\intR q_i\Lambda f_i \dxi = \intR(\Lambda^\star q_i)f_i \dxi$, we obtain
\beq\label{mo-diff}
  \bal
    &(t\EE_i)'=\ub{2t\intR
      \big(H_{2,i} + \sqrtnut\,H_{3,i} + 2\Lambda^\star q_i\big)f_i \dxi
      + 2\nu t^2\intR \bxi\cdot\bR_i f_i \dxi}_{\term I} \\
    &\qquad - \ub{\frac{4\nu}{\Gamma_i}\intR
      \big[\pt(t^2q_i)f_i+tq_i(\LL f_i-t\VV_i\cdot\nabla W_i)\big] \dxi}_{\term{II}}
      + \ub{4t\intR q_i(\bK*f_i)\cdot\nabla f_i \dxi}_{\term{III}}.
  \eal
\eeq
We use the following lemma to cancel the first integral in $\term I$
and estimate $\pt(t^2q_i)$ in $\term{II}$.

\begin{lemma}\label{lem-q}
Suppose that the bootstrap assumptions \eqref{b1} and \eqref{b2} hold on $[0,t_*]$.
For each $i$, there exists a function $q_i(t,\bxi)$, smooth in $\bxi$
with only angular Fourier modes $2$ and $3$, such that
\beq\label{adj-eq}
  2\Lambda^\star q_i + H_{2,i} + \sqrtnut\,H_{3,i} = 0.
\eeq
For all $0 < t \le t_*$ and $\bxi \in \R^2$, we have
\[
  |\Dxi^k q_i(t,\bxi)| \ls \brxi^{5-k} \quad (k = 0,1,2), \qquad
  t|\pt q_i(t,\bxi)| \ls_T \brxi^5.
\]
\end{lemma}

\begin{proof}
Fix $t \in (0,t_*]$.
We seek a solution of \eqref{adj-eq} of the form $q_i = q_{2,i}+\sqrtnut\,q_{3,i}$,
where $q_{m,i}$ has angular frequency $m$.
It suffices to solve
\beq\label{adj-m}
  2\Lambda^\star q_{m,i} = -H_{m,i}, \qquad m = 2,3.
\eeq
Writing $\bxi = |\bxi|(\cos\theta,\sin\theta)$, we set
\[
  \invDelta f = \frac 1 {2\pi}\log|\cdot|*f, \qquad
  \Omega(|\bxi|) = \frac{1-e^{-\frac{|\bxi|^2} 4}}{2\pi|\bxi|^2}.
\]
We obtain
\beq\label{adj-id}
  \Lambda^\star q = -\frac 1 G\Lambda(Gq)
  = -\half\ptheta\big(2\Omega q + \invDelta(Gq)\big).
\eeq
Writing $\bX_{ij} = |\bX_{ij}|(\cos\phi_{ij},\sin\phi_{ij})$ for $j \ne i$,
we obtain from \eqref{p-def} that
\[
  H_{m,i}(t,\bxi) = \bxi\cdot\bP_{m-1,i}(t,\bxi)
  = \frac{(-1)^{m-1}|\bxi|^m}{2\pi}\sum_{j\ne i}\frac{\Gamma_j}{|\bX_{ij}(t)|^m}
    \sin\big(m(\theta - \phi_{ij}(t))\big), \quad m = 2,3.
\]
We substitute \eqref{adj-id} into \eqref{adj-m}.
Since $\ptheta^2 H_{m,i} = -m^2H_{m,i}$, integrating in $\theta$
on the $m$th Fourier mode gives
\beq\label{q-eq}
  2\Omega q_{m,i} + \invDelta(Gq_{m,i})
  = -\frac 1 {m^2}\ptheta H_{m,i}.
\eeq
Existence follows from standard ODE theory (see~\cite{GWa,Ga,Smooth}).

Each Fourier coefficient of $\half GH_{m,i}$ is bounded in absolute value by
\[
  \frac{|\bxi|^me^{-\frac{|\bxi|^2} 4}}{16\pi^2}
    \sum_{j\ne i}\frac{|\Gamma_j|}{|\bX_{ij}(t)|^m}
  \ls |\bxi|^me^{-\frac{|\bxi|^2} 4},
\]
since \eqref{sep} and the bootstrap assumption \eqref{b1} imply
$|\bX_{ij}(t)| \ge \frac34$ for $j \ne i$.
Let $\psi = \invDelta(Gq_{m,i})$.
For $\bxi \ne \bzero$ and $k = 0,1,2$, the pointwise estimates in~\cite{Smooth} give
\[
  |\Dxi^k\psi(\bxi)|
  \ls \min\{|\bxi|^{m-k},|\bxi|^{-m-k}\}.
\]
Using $|\Dxi^j\Omega^{-1}| \ls \brxi^{2-j}$ and $|\Dxi^j\ptheta H_{m,i}| \ls |\bxi|^{m-j}$
for $0 \le j \le k$, we obtain
\[
  |\Dxi^k q_{m,i}|
  \us{\eqref{q-eq}} =
    \half\abs{\Dxi^k\sqb{\Omega^{-1}
    \pa{\psi+\frac 1 {m^2}\ptheta H_{m,i}}}}
  \ls \sum_{j=0}^k\brxi^{2-j}(1 + |\bxi|^{m-k+j})
  \ls \brxi^{m+2-k}.
\]
For the time derivative, \eqref{ctr-vel1}, \eqref{b2} and $\nu t \le 1$ give
\[
  t|\dot\bX_{ij}(t)| \le 2t\max_k|\dot\bX_k(t)|
  \ls t\pa{\max_k\sum_{\ell\ne k}
    \frac{|\Gamma_\ell|}{|\bX_{k\ell}(t)|}+\nu t}\ls_T1.
\]
A direct estimate then gives
\[
  |t\pt H_{m,i}| \le \frac{m|\bxi|^m}{2\pi}\sum_{j\ne i}|\Gamma_j|
    \frac{t|\dot\bX_{ij}|}{|\bX_{ij}|^{m+1}} \ls_T |\bxi|^m.
\]
Since the solution operator in \eqref{q-eq} is linear and independent of $t$,
the estimate for $k = 0$ gives $t|\pt q_{m,i}| \ls_T \brxi^{m+2}$.
Using $\nu t \le 1$, we conclude that
\[
  |\Dxi^k q_i| \ls \brxi^{4-k} + \sqrtnut\,\brxi^{5-k}
  \ls \brxi^{5-k},\;\;
    t|\pt q_i|=\abs{t\pt q_{2,i}
    + \sqrtnut\pa{\half q_{3,i}+t\pt q_{3,i}}}
  \ls_T \brxi^5.
\]
The proof is complete.
\end{proof}

\subsection{Estimate of \texorpdfstring{$t\EE_i(t)$}{the modulated second moment}}

Recall from \eqref{mo-diff} that $(t\EE_i)' = \term I-\term{II}+\term{III}$.
By \eqref{mo-wt} with $k = 8$ and \eqref{b2}, we have
\beq\label{mo8}
  \MM_8(f_i)^2 \le \half E_i \MM_{16}(W_i + G) \ls E_i, \qquad 0 < t \le t_*.
\eeq

\begin{lemma}\label{lem-i}
The first term in \eqref{mo-diff} satisfies $|\term I| \ls \nu t^2\sqrt{E_i}$.
\end{lemma}

\begin{proof}
By \eqref{adj-eq}, only the remainder in \eqref{v-exp} contributes to $\term I$.
Hence
\[
  |\term I| = 2\nu t^2\abs{\intR \bxi\cdot\bR_i f_i \dxi}
  \ls \nu t^2\MM_5(f_i) \us{\eqref{mo8}} \ls \nu t^2\sqrt{E_i}.
\]
\end{proof}

\begin{lemma}
The second term in \eqref{mo-diff} satisfies
$|\term{II}| \ls_T \nu t\sqrt{E_i}+\nu^2t^3$.
\end{lemma}

\begin{proof}
Integrating by parts and using $\Div\VV_i = 0$, we obtain
\bas
  \term{II}
  &\us{\eqref{mo-diff}} =
    \frac{4\nu}{\Gamma_i}\intR\Big[
    \ub{\pt(t^2q_i)}_{=t(2q_i+t\pt q_i)}f_i
    + tq_i\ub{\LL f_i}_{=\Delta f_i+\half\Div(\bxi f_i)}
    - t^2q_i\VV_i\cdot\ub{\nabla W_i}_{=\nabla f_i+\nabla G}
    \Big] \dxi \\
  &= \frac{4\nu t}{\Gamma_i}\intR\Big[
    \Big(2q_i + t\pt q_i + \Delta q_i - \half\bxi\cdot\nabla q_i
    + t\ub{\Div(q_i\VV_i)}_{=\VV_i\cdot\nabla q_i}\Big)f_i
    - tq_i\VV_i\cdot\ub{\nabla G}_{=-\half\bxi G}
    \Big] \dxi \\
  &=\ub{\frac{4\nu t}{\Gamma_i}\intR
    \sqb{2q_i+t\pt q_i+\Delta q_i+
    \pa{t\VV_i-\half\bxi}\cdot\nabla q_i}f_i \dxi}_{\term A}
    + \ub{\frac{2\nu t^2}{\Gamma_i}\intR q_iG\,\bxi\cdot\VV_i \dxi}_{\term B}.
\eas
For $\term A$, we use Lemmas~\ref{lem-v} and~\ref{lem-q} to bound the coefficient
of $f_i$ and obtain
\[
  |\term A| \ls_T \nu t\intR
    \big(\brxi^5 + t\brxi^8\big)|f_i| \dxi
  \ls_T \nu t\MM_8(f_i)
  \us{\eqref{mo8}}{\ls_T}\nu t\sqrt{E_i}.
\]
For $\term B$, we use \eqref{v-exp} to write
\[
  \term B = \frac{2\nu t^2}{\Gamma_i}\Bigg[
    \VV_i(t,\bzero)\cdot\ub{\intR \bxi Gq_i \dxi}_{=\bzero}
    + \ub{\intR Gq_i(H_{2,i}+\sqrtnut H_{3,i}) \dxi}_{=0}
    + \nu t\intR Gq_i\,\bxi\cdot\bR_i \dxi\Bigg].
\]
The first integral vanishes since $Gq_i$ has only angular modes $2$ and $3$.
The second vanishes by \eqref{adj-eq} and the identity
\[
  \intR Gq_i\Lambda^\star q_i \dxi
  = \intR q_i\Lambda(Gq_i) \dxi
  \us{\eqref{adj-id}} = -\intR Gq_i\Lambda^\star q_i \dxi.
\]
Thus, by \eqref{v-exp}, \eqref{b2} and Lemma~\ref{lem-q},
\beq\label{g-can}
  \intR q_iG\,\bxi\cdot\VV_i \dxi
  = \nu t\intR q_iG\,\bxi\cdot\bR_i \dxi
  = O(\nu t).
\eeq
It follows that
\[
  |\term B| \us{\eqref{g-can}} =
    \frac{2\nu^2t^3}{|\Gamma_i|}
    \abs{\intR q_iG\,\bxi\cdot\bR_i \dxi}
  \ls \nu^2t^3\intR \brxi^{10}G \dxi \ls \nu^2t^3.
\]
Adding the bounds for $\term A$ and $\term B$ proves the lemma.
\end{proof}

\begin{lemma}\label{lem-iii}
The third term in \eqref{mo-diff} satisfies $|\term{III}| \ls tE_i$.
\end{lemma}

\begin{proof}
We integrate by parts and interchange $\bxi$ and $\by$ in half of the resulting
double integral.
Applying the mean value theorem to $\nabla q_i$, we obtain
\bas
  |\term{III}|
  &\us{\eqref{mo-diff}} =
    4t\abs{\intR q_i(\bK*f_i)\cdot\nabla f_i \dxi}
    \us{\Div(\bK*f_i)=0} =
    4t\abs{\intR \nabla q_i\cdot(\bK*f_i)f_i \dxi} \\
  &\us{\bK(-\bx)=-\bK(\bx)} =
    2t\abs{\iintR
    \big(\nabla q_i(\bxi) - \nabla q_i(\by)\big)
    \cdot\bK(\bxi-\by)f_i(\bxi)f_i(\by) \dxi \dy} \\
  &\le
    2t\iintR
    \ub{|\nabla q_i(\bxi)-\nabla q_i(\by)|}
    _{\ls|\bxi-\by|(\brxi^3+\br\by^3)\ \text{by Lemma~\ref{lem-q} with }k=2}
    \ub{|\bK(\bxi-\by)|}_{=\frac 1 {2\pi|\bxi-\by|}}
    |f_i(\bxi)f_i(\by)| \dxi \dy \\
  &\ls
    t\iintR\!(\brxi^3 + \br\by^3)|f_i(\bxi)f_i(\by)| \dxi \dy
    \us{\eqref{mo-def1}} = 2t\!\MM_3(f_i)\MM_0(f_i)
    \us{\eqref{mo8}} \ls tE_i.
\eas
\end{proof}

\begin{proposition}
Suppose that the bootstrap assumptions \eqref{b1} and \eqref{b2} hold on $[0,t_*]$.
Then for each $i$ and all $0 < t \le t_*$, we have
\beq\label{mo-bound2}
  0 \le E_i(t) \ls_T (\nu t)^2, \qquad \MM_8(f_i(t)) \ls_T \nu t.
\eeq
\end{proposition}

\begin{proof}
The correction to $E_i$ satisfies
\beq\label{mo-cmp}
  \bal
    |\EE_i - E_i|
    &\us{\eqref{mo-mod}} =
      \frac{4\nu t}{|\Gamma_i|}\abs{\intR q_i f_i \dxi}
      \us{\text{Lemma~\ref{lem-q}}} \le C\nu t\,\MM_5(f_i)
      \le C\nu t\,\MM_8(f_i) \\
    &\us{\eqref{mo8}} \le C\nu t\sqrt{E_i}
      \le \frac14E_i + C^2(\nu t)^2.
  \eal
\eeq
We apply Young's inequality to the term containing $\sqrt{E_i}$
and use $t \le T$ to obtain
\beq\label{mo-est}
  \bal
    (t\EE_i)' &\us{\eqref{mo-diff}} =
      \term I - \term{II} + \term{III}
      \us{\text{Lemmas~\ref{lem-i}--\ref{lem-iii}}} \le
      \ub{C_T\nu t\sqrt{E_i}}_{
      \le \frac38E_i+\frac23C_T^2(\nu t)^2}
      + \ub{C_T\nu^2t^3}_{\le C_T T(\nu t)^2}
      + C_TtE_i \\
    &\le \pa{\frac38+C_Tt}E_i + C_T(\nu t)^2 \us{\eqref{mo-cmp}} \le
      \pa{\frac38+C_Tt}\frac43
      \big(\EE_i + C(\nu t)^2\big) + C_T(\nu t)^2 \\
    &\le \pa{\half+C_Tt}\EE_i + C_T(\nu t)^2.
  \eal
\eeq
Thus we get
\beq\label{mo-if}
  \big(\sqrt t\,e^{-C_Tt}\EE_i(t)\big)'
  = \frac{e^{-C_Tt}}{\sqrt t}
    \sqb{(t\EE_i)' - \pa{\half+C_Tt}\EE_i}
  \us{\eqref{mo-est}} \le C_T\nu^2t^{\frac32}e^{-C_Tt}.
\eeq
Integrating \eqref{mo-if} from $0$ to $t$ yields
\[
  \sqrt t\,e^{-C_Tt}\EE_i(t)
  - \ub{\lim_{s\to0^+}\sqrt s\,e^{-C_Ts}\EE_i(s)}
    _{=0\ \text{by }\eqref{mo-cmp},\,\eqref{mo-def2},\,\eqref{b2}}
  \le C_T\nu^2\int_0^t s^{\frac32}e^{-C_Ts} \dd s
  \le \frac25C_T\nu^2t^{\frac52}.
\]
This implies $\EE_i(t) \le \frac25C_Te^{C_Tt}(\nu t)^2$.
Since $t \le T$, we obtain
\[
  0 \us{\eqref{l1-mo}} \le \frac34E_i(t)
  \us{\eqref{mo-cmp}} \le \EE_i(t) + C(\nu t)^2
  \le C_T(\nu t)^2.
\]
The bound for $\MM_8(f_i(t))$ follows from \eqref{mo8}.
\end{proof}

\subsection{Relative entropy and Fisher information}

\begin{proposition}
Suppose that the bootstrap assumptions \eqref{b1} and \eqref{b2} hold on $[0,t_*]$.
Then for each $i$ and all $0 < t \le t_*$, we have
\beq\label{ent-est}
  \HH_i(t) + \int_0^t\II_i(s)\frac{\dd s} s \ls_T (\nu t)^2.
\eeq
\end{proposition}

\begin{proof}
Dividing \eqref{ent-id} by $s$ and integrating from $0$ to $t$, we obtain
\[
  \bal
    \HH_i(t) + \int_0^t\II_i(s)\frac{\dd s} s
    &= \frac{E_i(t)} 4 + \frac14\int_0^t E_i(s)\frac{\dd s} s
      - \ub{\lim_{s\to0^+}\pa{\frac{E_i(s)} 4-\HH_i(s)}}
      _{=0\ \text{by }\eqref{ent-mo},\,\eqref{mo-bound2}} \\
    &\us{\eqref{mo-bound2}} \le
      \frac{C_T} 4(\nu t)^2 + \frac{C_T\nu^2} 4\int_0^t s \dd s
      \ls_T (\nu t)^2.
  \eal
\]
\end{proof}

\subsection{Estimate for the velocity}

\begin{lemma}
For each $i$ and all $0 < t \le T$, we have
\[
  \|\bK*f_i(t)\|_{\Lxi\infty}^2 \ls \II_i(t),
\]
where $\II_i(t)$ denotes the relative Fisher information defined in \eqref{ent-def}.
\end{lemma}

\begin{proof}
Fix $t \in (0,T]$.
We have
\[
  \|\bK*f_i\|_{\Lxi\infty}
  \ls \|f_i\|_{\Lxi 4} + \|f_i\|_{\Lxi 1}
    \;\us{\mathclap{\text{Sobolev, Csisz\'ar--Kullback}}}{\ls\vphantom{\|f_i\|_{H^1_{\bxi}}}}\;
    \|f_i\|_{H^1_{\bxi}(\R^2)} + \sqrt{2\HH_i}
    \;\us{\mathclap{\text{log-Sobolev}}}{\le\vphantom{\|f_i\|_{H^1_{\bxi}}}}\;
    \|f_i\|_{H^1_{\bxi}(\R^2)} + \sqrt{2\II_i}.
\]
It remains to show that $\|f_i\|_{H^1_{\bxi}(\R^2)}^2 \ls \II_i$.
Since $f_i = (\sqrt{W_i}+\sqrt G)(\sqrt{W_i}-\sqrt G)$, we have
\[
  \|f_i\|_{\Lxi 2}^2
  \le \ub{\|\sqrt{W_i}+\sqrt G\|_{\Lxi\infty}^2}
    _{\ls 1\ \text{by }\eqref{w-inf}}
    \ub{\|\sqrt{W_i} - \sqrt G\|_{\Lxi 2}^2}
    _{\le\HH_i\ \text{by }\eqref{sqrt-est}}
  \ls \HH_i \le \II_i.
\]
To estimate $\nabla f_i$, we use $\nabla G = -\half\bxi G$ to write
\[
  \nabla f_i = W_i\nabla\log\frac{W_i} G - \half\bxi f_i.
\]
Integrating by parts, we obtain
\[
  \bal
    \|\nabla f_i\|_{\Lxi 2}^2
    &= \intR W_i\nabla\log\frac{W_i} G\cdot\nabla f_i \dxi
      \;\ub{-\frac14\intR\bxi\cdot\nabla(f_i^2)\dxi}
      _{=\half\|f_i\|_{\Lxi 2}^2} \\
    &\le \|W_i\|_{\Lxi\infty}^{\half}\sqrt{\II_i}\,
      \|\nabla f_i\|_{\Lxi 2} + \half\|f_i\|_{\Lxi 2}^2
      \le \half\|\nabla f_i\|_{\Lxi 2}^2 + C\II_i,
  \eal
\]
where we used \eqref{w-inf} and Young's inequality.
Hence $\|f_i\|_{H^1_{\bxi}(\R^2)}^2 \ls \II_i$.
\end{proof}

\begin{corollary}\label{cor-bs}
Suppose that the bootstrap assumptions \eqref{b1} and \eqref{b2} hold on $[0,t_*]$.
Then for each $i$ and all $0 < t \le t_*$, we have
\beq\label{bs-int}
  \frac 1 {\nu^2}\int_0^t
    \|\bK*f_i(s)\|_{\Lxi\infty}^2\frac{\dd s} s \ls_T t^2.
\eeq
\end{corollary}

\subsection{Supersolution method adapted to interacting vortices}\label{sup}

We fix $i \in \{1,\ldots,N\}$ and write
\[
  r = r(t,\bx) = |\bx - \bX_i(t)|, \qquad
  r_{ij} = r_{ij}(t) = |\bX_i(t) - \bX_j(t)| \quad (j \ne i).
\]

In~\cite{Smooth}, a Gaussian supersolution was used to prove pointwise decay
of a corrector in the approximate vortex profile.
Here we adapt this method to interacting vortices.
Throughout this subsection, we assume \eqref{sep}, \eqref{b1} and \eqref{b2}.

The Gaussian $\frac 1 {\nu t}G(\bxi) = \frac 1 {4\pi\nu t}e^{-r^2/(4\nu t)}$ does
not suffice because the strain induced by the other vortices can produce an error
of order one in the rescaled equation as $\nu \to 0$.
We therefore look for a modified Gaussian supersolution of the form
\beq\label{s-def}
  S_i(t,\bx) = \frac A {\nu t}
    \exp\!\pa{B_0 + J_i(t) - \frac{\lambda(t)h_i(t,\bx)}{\nu t}},
\eeq
where $\lambda(t) > 0$ and the constants $A,B_0 > 0$ will be chosen below.
Writing $\wtd S_i(t,\bxi) = \nu t\,S_i(t,\bx)$ as in \eqref{ctr-def},
we seek $h_i,\lambda,J_i,A,B_0$ such that, for $0 < t \le t_*$ and $\bx \in \R^2$,
\beq\label{s-cmp}
  G(\bxi) \le \wtd S_i(t,\bxi) \le C_Te^{-c_T|\bxi|^2}, \qquad
  (\pt + \bu\cdot\nabla - \nu\Delta)S_i \ge 0 \quad \text{on }\{w_i > S_i\}.
\eeq
We will use \eqref{s-cmp} in Section~\ref{decay} to obtain a uniform
Gaussian bound on $W_i$.

The function $S_i$ in \eqref{s-def} satisfies
\beq\label{s-eq}
  \frac{(\pt+\bu\cdot\nabla-\nu\Delta)S_i}{S_i}
  = J_i'(t)
  + \frac{\lambda\Delta h_i-1} t
  + \frac{\lambda(h_i-\lambda|\nabla h_i|^2)}{\nu t^2}
  - \frac{(\pt+\bu\cdot\nabla)(\lambda h_i)}{\nu t}.
\eeq

\paragraph{The radial weight $h_i(t,x)$.}
To retain Gaussian decay in \eqref{s-def}, we require $h_i \sim r^2$.
Since the last term in \eqref{s-eq} carries a minus sign, we need an upper bound
on $(\pt+\bu\cdot\nabla)h_i$.

\begin{proposition}\label{prop-h}
There exists a function $h_i = h_i(t,r)$ such that for $0 < t \le t_*$
and $\bx \in \R^2$,
\begin{gather}
  \half r^2 \le h_i \le r^2, \qquad |\nabla h_i|^2 \le 8h_i, \qquad |\Delta h_i| \ls 1, \label{h-est} \\
  (\pt + \bu\cdot\nabla)h_i \le C_0 h_i + C_0\sqrt{h_i}
    \pa{\nu t+\frac{\|\bK*f_i(t)\|_{\Lxi\infty}} \sqrtnut}, \label{h-drift}
\end{gather}
where $C_0 > 0$ is independent of $\nu$ and $t_*$.
\end{proposition}

\begin{proof}
Near $\bX_j(t)$, $j \ne i$, the velocity induced by the $j$th vortex can
be of order $|\Gamma_j|/\sqrtnut$.
Adapting the energy weights of~\cite{Ga,DoG,Collapse}, we make $h_i$ constant
on a thin annulus through each $\bX_j(t)$ by cutting off
the radial derivative of $r^2$.

Let $\delta > 0$ be a small constant independent of $T$ and $\nu$, to be chosen below.
For fixed $t$, we define the annuli and their unions by
\[
  \bal
    \mathcal A_{ij}(\delta) &= \set{\bx\in\R^2:\abs{\frac r {r_{ij}}-1}\le \delta},
    &\mathcal A_i(\delta) &= \bigcup_{j\ne i}\mathcal A_{ij}(\delta), \\
    \mathcal A_{ij}(2\delta) &= \set{\bx\in\R^2:\abs{\frac r {r_{ij}}-1}\le 2\delta},
    &\mathcal A_i(2\delta) &= \bigcup_{j\ne i}\mathcal A_{ij}(2\delta).
  \eal
\]
On the circle centered at $\bX_i(t)$ and passing through $\bX_j(t)$,
we have $r/r_{ij} = 1$.
We therefore cut off near $1$ by choosing a smooth
function $\chi\colon[0,\infty) \to [0,1]$ such that
\[
  \chi(a) =
  \begin{cases}
    0 & \text{if } |a - 1| \le \delta, \\
    1 & \text{if } |a - 1| \ge 2\delta.
  \end{cases}
\]
Substituting $a = r/r_{ij}$, we obtain
\[
  \chi\!\pa{\frac r {r_{ij}}} =
  \begin{cases}
    0 & \text{if } \bx \in \mathcal A_{ij}(\delta), \\
    1 & \text{if } \bx \notin \mathcal A_{ij}(2\delta).
  \end{cases}
\]
To cut off the radial derivative of $r^2$ on all these annuli at once, we set
\beq\label{chi-def}
  \chi_i(t,\rho) = \prod_{j\ne i}\chi\!\pa{\frac \rho {r_{ij}}}, \qquad
  h_i(t,\bx) = 2\int_0^r \rho\chi_i(t,\rho) \dd \rho.
\eeq
Thus $\partial_r h_i = 2r\chi_i(t,r)$ vanishes on $\mathcal A_i(\delta)$
and equals $2r$ outside $\mathcal A_i(2\delta)$.
In particular, $h_i = r^2$ near $\bX_i(t)$, so $h_i$ is smooth
in $\bx$ even at the center.

We begin with the first estimate in \eqref{h-est}.
Set $I_{ij} = [(1-2\delta)r_{ij},(1+2\delta)r_{ij}]$ for $j \ne i$.
By \eqref{chi-def},
\[
  \bal
    0 \le r^2 - h_i
    &= 2\int_0^r \rho\big(1 - \chi_i(t,\rho)\big) \dd \rho
      \le 2r\sum_{j\ne i}\int_0^r\mathbf 1_{I_{ij}}(\rho) \dd \rho
      = 2r\sum_{j\ne i}\big|[0,r]\cap I_{ij}\big| \\
    &= 2r\!\!\sum_{j\ne i,\,(1-2\delta)r_{ij}\le r}\!\!\big|[0,r]\cap I_{ij}\big|
      \le 2r\!\!\sum_{j\ne i,\,(1-2\delta)r_{ij}\le r}\!\!|I_{ij}|
      = 2r\!\!\sum_{j\ne i,\,r_{ij}\le r/(1-2\delta)}\!\!4\delta r_{ij} \\
    &\le 2r\sum_{j\ne i}4\delta\frac r {1-2\delta}
      = \frac{8(N-1)\delta}{1-2\delta}r^2
      \le \frac{8N\delta}{1-2\delta}r^2.
  \eal
\]
We now fix $\delta$ small enough so that $8N\delta/(1-2\delta) \le 1/2$.
This gives $\half r^2 \le h_i \le r^2$.

We now prove the second inequality in \eqref{h-est}.
Differentiating \eqref{chi-def} and using $0 \le \chi_i \le 1$
and $r^2 \le 2h_i$, we obtain
\[
  \nabla h_i = 2(\bx - \bX_i)\chi_i(t,r), \qquad
  |\nabla h_i|^2 = 4r^2\chi_i(t,r)^2 \le 4r^2 \le 8h_i.
\]

For the third inequality in \eqref{h-est}, we differentiate once more to obtain
\[
  \Delta h_i = 4\chi_i(t,r) + 2r\partial_r\chi_i(t,r), \qquad
  r\partial_r\chi_i(t,r) = \sum_{j\ne i}\frac r {r_{ij}}\chi'\!\pa{\frac r {r_{ij}}}
    \prod_{k\ne i,j}\chi\!\pa{\frac r {r_{ik}}}.
\]
Since $\operatorname{supp}\chi' \subset [1-2\delta,1+2\delta]$ and $0 \le \chi \le 1$,
\[
  |r\partial_r\chi_i(t,r)|
  \le \sum_{j\ne i}\frac r {r_{ij}}\abs{\chi'\!\pa{\frac r {r_{ij}}}}
  \le (N - 1)(1 + 2\delta)\|\chi'\|_{L^\infty} \ls 1.
\]
Thus $|\Delta h_i| \le 4+2|r\partial_r\chi_i(t,r)| \ls 1$.

We now prove \eqref{h-drift}.
Using $W_i = G+f_i$ and $(\bK*G)(\bxi) \perp \nabla h_i$, we write
\[
  (\pt + \bu\cdot\nabla)h_i
  = \ub{(\pt+\dot\bX_i\cdot\nabla)h_i}_{\term I}
  + \ub{(\bU_i-\dot\bX_i)\cdot\nabla h_i}_{\term{II}}
  + \ub{\frac{\Gamma_i} \sqrtnut(\bK*f_i)(\bxi)\cdot\nabla h_i}_{\term{III}}.
\]

\noindent\textit{Estimate of $\term I$.}
Applying $\pt+\dot\bX_i\cdot\nabla$ directly to \eqref{chi-def}, we obtain
\[
  \term I = 2r\chi_i(t,r)\ub{(\pt+\dot\bX_i\cdot\nabla)r}_{=0}
  + 2\int_0^r \rho\pt\chi_i(t,\rho) \dd\rho.
\]
Hence
\[
  |\term I| \le 2\int_0^r \rho\,|\pt\chi_i(t,\rho)| \dd\rho
  \le r^2\|\pt\chi_i(t,\cdot)\|_{L^\infty}
  \us{\eqref{h-est}} \le 2h_i\|\pt\chi_i(t,\cdot)\|_{L^\infty}.
\]
To prove $|\term I| \ls h_i$, it therefore suffices to show
that $\|\pt\chi_i(t,\cdot)\|_{L^\infty} \ls 1$.
Differentiating each factor in \eqref{chi-def} at fixed $\rho$, we obtain
\[
  \pt\chi\!\pa{\frac \rho {r_{ij}}}
  = \chi'\!\pa{\frac \rho {r_{ij}}}\pt\!\pa{\frac \rho {r_{ij}}}
  = -\frac{\dot r_{ij}}{r_{ij}}\frac \rho {r_{ij}}\chi'\!\pa{\frac \rho {r_{ij}}}.
\]
For $j \ne i$, we have
\[
  r_{ij} \us{\eqref{sep},\,\eqref{b1}} \ge
    1 - \frac28 = \frac34, \qquad
  |\dot r_{ij}| \le |\dot\bX_{ij}| \le |\dot\bX_i| + |\dot\bX_j|
  \us{\eqref{ctr-vel1},\,\eqref{b2},\,\nu t\le1} \ls 1.
\]
Since $0 \le \chi \le 1$ and $\operatorname{supp}\chi' \subset [1-2\delta,1+2\delta]$,
the product rule gives
\[
  \|\pt\chi_i(t,\cdot)\|_{L^\infty}
  \le \sum_{j\ne i}\frac{|\dot r_{ij}|}{r_{ij}}\sup_{a\ge0}|a\chi'(a)|
  \le (1 + 2\delta)\|\chi'\|_{L^\infty}\sum_{j\ne i}\frac{|\dot r_{ij}|}{r_{ij}} \ls 1.
\]

\noindent\textit{Estimate of $\term{II}$.}
We claim that $|\term{II}| \ls h_i+\nu t\sqrt{h_i}$.
It suffices to show that
\beq\label{u-est}
  |\bU_i(t,\bx) - \dot\bX_i| \ls r + \nu t
  \qquad \text{whenever }\nabla h_i \ne \bzero.
\eeq
Indeed, $\term{II} = 0$ when $\nabla h_i = \bzero$.
Otherwise, this bound gives
\[
  |\term{II}| = \big|(\bU_i - \dot\bX_i)\cdot\nabla h_i\big|
  \ls (r + \nu t)|\nabla h_i|
  \us{\eqref{h-est}} \le (\sqrt{2h_i} + \nu t)\sqrt{8h_i}
  \ls h_i + \nu t\sqrt{h_i}.
\]
To prove the velocity bound~\eqref{u-est}, we write
\[
  \bal
    \bU_i(t,\bx) - \dot\bX_i
    &= \sum_{j\ne i}\Gamma_j(\bK*w_j)(t,\bx) - \dot\bX_i \\
    &= \sum_{j\ne i}\Gamma_j\big[(\bK*w_j)(t,\bx) - \bK(\bX_{ij})\big]
      + \pa{\sum_{j\ne i}\Gamma_j\bK(\bX_{ij})-\dot\bX_i}.
  \eal
\]
The last term satisfies
\[
  \abs{\sum_{j\ne i}\Gamma_j\bK(\bX_{ij})-\dot\bX_i}
  \us{\eqref{ctr-vel1},\,\eqref{b2},\,\nu t\le1} \ls \nu t.
\]
To estimate the first sum, we first show that $\nabla h_i = \bzero$
on $\mathcal A_i(\delta)$.
If $\bx \in \mathcal A_i(\delta)$, then $\bx \in \mathcal A_{ij}(\delta)$
for some $j \ne i$.
Hence
\[
  \abs{\frac r {r_{ij}}-1} \le \delta
  \quad \Longrightarrow \quad
  \chi\!\pa{\frac r {r_{ij}}} = 0
  \quad \Longrightarrow \quad
  \nabla h_i = 2(\bx - \bX_i)\prod_{k\ne i}\chi\!\pa{\frac r {r_{ik}}} = \bzero.
\]
Thus, wherever $\nabla h_i \ne \bzero$,
we have $\bx \notin \mathcal A_i(\delta)$ and hence
\[
  |\bx - \bX_j| \ge |r - r_{ij}| \ge \delta r_{ij} \ge 3\delta/4
  \qquad (j \ne i).
\]
For each $j \ne i$, we split
\[
  (\bK*w_j)(t,\bx) - \bK(\bX_{ij})
  = \big[(\bK*w_j)(t,\bx) - \bK(\bx - \bX_j)\big]
  + \big[\bK(\bx - \bX_j) - \bK(\bX_{ij})\big].
\]
For the first difference, we write
\[
  (\bK*w_j)(t,\bx)
  \us{\eqref{ctr-def}} =
    \intR \bK(\bx - \bX_j - \sqrtnut\,\by)W_j(t,\by) \dy.
\]
We apply \eqref{k-exp}--\eqref{k-rem} with $(\bz,F,\bxi) = (\bx-\bX_j,W_j,\bzero)$
and $\rho_0 = 3\delta/4$.
Since $W_j$ has unit mass and zero first moment, we obtain
\[
  |(\bK*w_j)(t,\bx) - \bK(\bx - \bX_j)|
  \us{\eqref{w-inf}} \ls
    \nu t\big(\MM_2(W_j) + \sqrtnut\,\MM_8(W_j)^{\half}\big)
  \us{\eqref{b2},\,\nu t\le1} \ls \nu t.
\]
For the second difference, the Biot--Savart formula gives
\[
  |\bK(\bx - \bX_j) - \bK(\bX_{ij})|
  = \frac r {2\pi|\bx-\bX_j|\,r_{ij}} \ls r.
\]
Summing with weights $|\Gamma_j|$ and adding the error in the center velocity,
we obtain $|\bU_i-\dot\bX_i| \ls r+\nu t$ wherever $\nabla h_i \ne \bzero$.
This proves the claim.

\noindent\textit{Estimate of $\term{III}$.}
The second inequality in \eqref{h-est} gives
\[
  |\term{III}| \le \frac{|\Gamma_i|} \sqrtnut\|\bK*f_i(t)\|_{\Lxi\infty}|\nabla h_i|
  \le \frac{|\Gamma_i|} \sqrtnut\|\bK*f_i(t)\|_{\Lxi\infty}\sqrt{8h_i}.
\]

Adding the three bounds, we find $C_0 > 0$ independent of $\nu$ and $t_*$ such that
\[
  (\pt + \bu\cdot\nabla)h_i \le |\term I| + |\term{II}| + |\term{III}|
  \le C_0h_i + C_0\sqrt{h_i}\pa{\nu t+\frac{\|\bK*f_i(t)\|_{\Lxi\infty}} \sqrtnut}.
\]
\end{proof}

\paragraph{Choice of the Gaussian width.}
By \eqref{h-est}, the width of the Gaussian in \eqref{s-def} is comparable
to $\sqrt{\nu t/\lambda(t)}$.
We let $\lambda$ decrease to compensate for the term $C_0h_i$ in \eqref{h-drift}.

\begin{lemma}\label{lem-lam}
Let $h_i$ and $C_0$ be as in Proposition~\ref{prop-h}.
There exists a decreasing function $\lambda \in C^1([0,T])$, independent of $\nu$
and $t_*$, such that for $0 < t \le t_*$ and $\bx \in \R^2$,
\begin{gather}
  0 < \lambda(T) \le \lambda(t) \le \frac 1 {32}, \qquad
  h_i - \lambda|\nabla h_i|^2 \ge \frac34h_i, \label{lam-est} \\
  (\pt + \bu\cdot\nabla)(\lambda h_i)
    \le C_0\lambda\sqrt{h_i}
    \pa{\nu t+\frac{\|\bK*f_i(t)\|_{\Lxi\infty}} \sqrtnut}.
  \label{lam-tr}
\end{gather}
\end{lemma}

\begin{proof}
For any positive $\lambda \in C^1([0,T])$, the product rule gives
\[
  \bal
    (\pt + \bu\cdot\nabla)(\lambda h_i)
    &= \lambda'h_i + \lambda(\pt + \bu\cdot\nabla)h_i \\
    &\us{\eqref{h-drift}} \le
      (\lambda' + C_0\lambda)h_i + C_0\lambda\sqrt{h_i}
      \pa{\nu t+\frac{\|\bK*f_i(t)\|_{\Lxi\infty}} \sqrtnut}.
  \eal
\]
To obtain \eqref{lam-tr}, we cancel the first term on the right by taking
\[
  \lambda' + C_0\lambda = 0, \qquad \lambda(0) = \frac 1 {32},
  \qquad \text{so that} \qquad \lambda(t) = \frac{e^{-C_0t}}{32}.
\]
It remains to prove \eqref{lam-est}.
Since $0 < \lambda(T) \le \lambda(t) \le 1/32$ on $[0,T]$, we have
\[
  h_i - \lambda|\nabla h_i|^2
  \us{\eqref{h-est}} \ge (1 - 8\lambda)h_i \ge \frac34h_i.
\]
\end{proof}

\paragraph{Choice of the Gaussian amplitude.}
In self-similar variables, \eqref{s-def} reads
\[
  \wtd S_i(t,\bxi) = Ae^{B_0+J_i(t)-\lambda(t)\wtd h_i(t,\bxi)},
  \qquad \wtd h_i(t,\bxi) = \frac{h_i(t,\bx)}{\nu t},
  \qquad \bx = \bX_i(t) + \sqrtnut\,\bxi.
\]

\begin{lemma}\label{lem-s}
Assume \eqref{sep} and suppose that the bootstrap assumptions \eqref{b1}
and \eqref{b2} hold on $[0,t_*]$.
Let $h_i$ and $\lambda$ be as in Proposition~\ref{prop-h}
and Lemma~\ref{lem-lam}, respectively.
There exist constants $A,B_0 > 0$, independent of $\nu$ and $t_*$,
and a function $J_i$ such that $S_i$ in \eqref{s-def} satisfies \eqref{s-cmp}
with $c_T = \lambda(T)/2$.
More precisely, for $0 < t \le t_*$ and $\bx \in \R^2$, we have
\[
  G(\bxi) \le \wtd S_i(t,\bxi) \le C_Te^{-\lambda(T)|\bxi|^2/2}, \qquad
  (\pt + \bu\cdot\nabla - \nu\Delta)S_i \ge 0 \quad \text{on }\{w_i > S_i\}.
\]
\end{lemma}

\begin{proof}
\textit{Construction of $J_i$.}
Writing $a_i(t) = \|\bK*f_i(t)\|_{\Lxi\infty}$, we obtain
\ba
  \frac{(\pt+\bu\cdot\nabla-\nu\Delta)S_i}{S_i}
  &\us{\mathmakebox[3em]{\eqref{s-eq}}} =
    J_i' + \frac{\lambda\Delta h_i-1} t
    + \frac{\lambda(h_i-\lambda|\nabla h_i|^2)}{\nu t^2}
    - \frac{(\pt+\bu\cdot\nabla)(\lambda h_i)}{\nu t} \notag \\*
  &\us{\mathmakebox[3em]{\substack{\eqref{h-est}\\\eqref{lam-est}}}} \ge
    J_i' - \frac Ct + \frac{3\lambda h_i}{4\nu t^2}
    - \frac{(\pt+\bu\cdot\nabla)(\lambda h_i)}{\nu t} \notag \\*
  &\us{\mathmakebox[3em]{\eqref{lam-tr}}} \ge
    J_i' - \frac Ct + \frac{3\lambda h_i}{4\nu t^2}
    - \frac{C_0\lambda\sqrt{h_i}}{\nu t}\pa{\nu t+\frac{a_i(t)} \sqrtnut} \notag \\*
  &\us{\mathmakebox[3em]{\text{Young}}} \ge
    J_i' - \frac Ct + \frac{3\lambda h_i}{4\nu t^2}
    - \frac{\lambda h_i}{4\nu t^2}
    - C\pa{\nu t^2+\frac{a_i(t)^2}{\nu^2t}} \notag \\*
  &\mathrel{\mathmakebox[3em]{=}}
    \sqb{J_i' - C\pa{\nu t^2+\frac{a_i(t)^2}{\nu^2t}}}
    + \frac1t\sqb{\frac{\lambda h_i}{2\nu t} - C}.
  \label{s-rem}
\ea
Here $C$ is independent of $A$, $B_0$ and $J_i$.
For any $B_0 \ge C$, we make the first bracket nonnegative by setting
\[
  J_i(t) = B_0\int_0^t\pa{\nu s^2+\frac{a_i(s)^2}{\nu^2s}} \dd s.
\]
Corollary~\ref{cor-bs} gives
\[
  0 \le J_i(t) \us{\eqref{bs-int}} \le
    B_0\pa{\frac{\nu t^3} 3+C_Tt^2}
  \us{\nu t\le1}{\ls_T}B_0 t^2.
\]

We now fix $B_0 \ge C$ large enough that $8\lambda(T)B_0 \ge C$.
By \eqref{h-est} and \eqref{lam-est},
\[
  \frac12|\bxi|^2 \le \wtd h_i(t,\bxi) \le |\bxi|^2,
  \qquad 0 < \lambda(T) \le \lambda(t) \le \frac1{32}.
\]

\noindent\textit{Lower bound.}
By \eqref{w-inf}, we can choose $A \ge (4\pi)^{-1}$ such that $W_i \le A$.
Since $J_i \ge 0$, we have
\beq\label{s-low}
  \wtd S_i(t,\bxi)
  = Ae^{B_0+J_i(t)-\lambda(t)\wtd h_i}
  \ge Ae^{B_0-|\bxi|^2/32}
  \ge \frac1{4\pi}e^{-|\bxi|^2/4} = G(\bxi).
\eeq

\noindent\textit{Upper bound.}
Using $J_i(t) \ls_T B_0t^2$, we obtain
\[
  \wtd S_i(t,\bxi)
  = Ae^{B_0+J_i(t)}e^{-\lambda(t)\wtd h_i}
  \le Ae^{B_0+J_i(t)}e^{-\lambda(T)|\bxi|^2/2}
  \le C_Te^{-\lambda(T)|\bxi|^2/2}.
\]

\noindent\textit{Supersolution inequality.}
The lower bound \eqref{s-low} gives
\[
  |\bxi|^2 \le 32B_0
  \quad \Longrightarrow \quad
  \wtd S_i \ge Ae^{B_0-|\bxi|^2/32} \ge A \ge W_i.
\]
Thus $w_i > S_i$ implies $W_i > \wtd S_i$ and hence $|\bxi|^2 > 32B_0$.
On this set, our choices of $J_i$ and $B_0$ give
\[
  \frac{(\pt+\bu\cdot\nabla-\nu\Delta)S_i}{S_i}
  \us{\eqref{s-rem}} \ge \frac1t\pa{\frac{\lambda(t)\wtd h_i} 2-C}
  \ge \frac1t\pa{\frac{\lambda(T)|\bxi|^2} 4-C}
  \ge \frac{8\lambda(T)B_0-C} t \ge 0.
\]
\end{proof}

\subsection{Uniform Gaussian decay and higher moment estimates}\label{decay}

\begin{lemma}\label{lem-g}
Under \eqref{sep}, \eqref{b1} and \eqref{b2}, each profile $W_i$, $1 \le i \le N$,
satisfies the Gaussian bound
\beq\label{g-decay}
  W_i(t,\bxi) \le C_Te^{-c_T|\bxi|^2}
  \qquad (0 < t \le t_*,\ \bxi \in \R^2),
\eeq
where the constants $C_T > 0$ and $0 < c_T \le \frac14$ are independent
of $\nu$ and $t_*$.
\end{lemma}

\begin{proof}
Since the initial datum for $w_i$ is a Dirac mass, we begin the comparison
at time $s > 0$ and then let $s \to 0^+$.
By \eqref{ns-split} and Lemma~\ref{lem-s}, $(\pt+\bu\cdot\nabla-\nu\Delta)(w_i-S_i) \le 0$
on $\{w_i > S_i\}$.
Kato's inequality gives
\[
  (\pt + \bu\cdot\nabla - \nu\Delta)(w_i - S_i)_+ \le 0 \qquad \text{in distributions}.
\]
For $0 < s < t \le t_*$, we integrate over $(s,t)\times\R^2$ and use $\Div\bu = 0$.
At time $s$, we set $\bx = \bX_i(s)+\sqrt{\nu s}\,\bxi$, so that $\dx = \nu s\,\dxi$.
The lower bound \eqref{s-low} then gives
\[
  \bal
    \intR(w_i - S_i)_+(t) \dx
    &\le \intR(w_i - S_i)_+(s) \dx
      = \intR\big(W_i(s,\bxi) - \wtd S_i(s,\bxi)\big)_+ \dxi \\
    &\le \intR(W_i(s,\bxi) - G(\bxi))_+ \dxi
      \le \|f_i(s)\|_{\Lxi 1} \le \MM_8(f_i(s))
      \us{\eqref{mo-bound2}} \le C_T\nu s.
  \eal
\]
Letting $s \to 0^+$ gives $w_i \le S_i$, or equivalently $W_i \le \wtd S_i$.
Lemma~\ref{lem-s} now yields \eqref{g-decay}.
\end{proof}

The Gaussian bound \eqref{g-decay} gives
\[
  \MM_{32}(W_i(t) + G)
  \le C_T\intR\brxi^{32}e^{-c_T|\bxi|^2} \dxi \ls_T 1.
\]
Applying \eqref{mo-wt} with $k = 16$, we obtain
\beq\label{mo16}
  \MM_{16}(f_i(t))
  \le \pa{\frac{E_i(t)\MM_{32}(W_i(t)+G)} 2}^{\half}
  \us{\eqref{mo-bound2}}{\ls_T}\nu t, \qquad 0 < t \le t_*.
\eeq

\subsection{Center estimates}

\begin{proposition}\label{prop-ctr}
Assume \eqref{sep} and suppose that the bootstrap assumptions \eqref{b1}
and \eqref{b2} hold on $[0,t_*]$.
Then for all $0 < t \le t_*$, we have
\beq\label{ctr-vel2}
  \max_i\abs{\dot\bX_i(t) - \sum_{j\ne i}\Gamma_j\bK(\bX_{ij}(t))}
  \ls_T (\nu t)^2.
\eeq
The position estimate \eqref{ctr-est} also holds on $(0,t_*]$.
\end{proposition}

\begin{proof}
\textit{Velocity estimate \eqref{ctr-vel2}.}
To exploit the vanishing first moments of $f_i$ and $f_j$ as in~\cite{Collapse},
we first isolate the interaction of the two Gaussian profiles.
Since $(G*G)(\bxi) = (8\pi)^{-1}e^{-\frac{|\bxi|^2} 8}$, the Biot--Savart law
for radial vorticity gives
\beq\label{gg}
  \iintR
    \bK\big(\bX_{ij} + \sqrtnut(\bxi - \by)\big)
    G(\bxi)G(\by) \dxi \dy
  = \bK(\bX_{ij})
    \pa{1-e^{-\frac{|\bX_{ij}|^2}{8\nu t}}}.
\eeq
For the difference, we use
\beq\label{ww-diff}
  W_i(\bxi)W_j(\by) - G(\bxi)G(\by)
  = f_i(\bxi)W_j(\by) + G(\bxi)f_j(\by).
\eeq
Substituting \eqref{ww-diff} and \eqref{gg} into \eqref{ctr-eq}, we obtain
\[
  \bal
    &\dot\bX_i - \sum_{j\ne i}\Gamma_j\bK(\bX_{ij})
      = \sum_{j\ne i}\Gamma_j\Bigg[
      - \ub{\bK(\bX_{ij})e^{-\frac{|\bX_{ij}|^2}{8\nu t}}}_{\term I} \\
    &\qquad + \ub{\iintR
      \bK\big(\bX_{ij} + \sqrtnut(\bxi - \by)\big)
      f_i(\bxi)W_j(\by) \dxi \dy}_{\term{II}} \\
    &\qquad + \ub{\iintR
      \bK\big(\bX_{ij} + \sqrtnut(\bxi - \by)\big)
      G(\bxi)f_j(\by) \dxi \dy}_{\term{III}}\Bigg].
  \eal
\]
By \eqref{sep} and \eqref{b1}, $|\bX_{ij}| \ge \frac34$.
Hence $|\term I| \ls e^{-\frac 9 {128\nu t}} \ls (\nu t)^2$.

For $\term{II}$ and $\term{III}$, we apply Lemma~\ref{lem-k}
with $(\bz,F) = (\bX_{ij},W_j)$ and $(\bX_{ji},G)$, respectively.
Since $\intR f_k\dxi = 0$ and $\intR\bxi f_k\dxi = \bzero$ for $k = i,j$,
the constant and linear terms vanish.
Using the oddness of $\bK$ in $\term{III}$, we obtain
\[
  \bal
    \term{II}&=\intR\pa{\frac{\nu t} 2 D^2\bK(\bX_{ij})[\bxi,\bxi]
      + \bR_{W_j}(t,\bX_{ij},\bxi)}f_i(\bxi)\dxi, \\
    \term{III}&=-\intR\pa{\frac{\nu t} 2 D^2\bK(\bX_{ji})[\by,\by]
      + \bR_G(t,\bX_{ji},\by)}f_j(\by)\dy.
  \eal
\]
For $F = W_j$ or $G$ and $|\bz| \ge \frac34$, we have
\[
  |\bR_F(t,\bz,\bxi)| \us{\eqref{k-rem}} \ls
    (\nu t)^{\frac32}\|F\|_{\Lxi\infty}^{\half}
    \big(|\bxi|^4 + \MM_8(F)^{\half}\big)
  \us{\eqref{w-inf},\,\eqref{b2}} \ls
    (\nu t)^{\frac32}\brxi^4.
\]
Since $|D^2\bK(\bX_{ij})| \ls 1$ and $\nu t \le 1$, we obtain
\[
  |\term{II}| \ls \nu t\,\MM_4(f_i) \us{\eqref{mo-bound2}}{\ls_T}(\nu t)^2,
  \qquad
  |\term{III}| \ls \nu t\,\MM_4(f_j) \us{\eqref{mo-bound2}}{\ls_T}(\nu t)^2.
\]
Summing with weights $|\Gamma_j|$ and taking the maximum over $i$
gives \eqref{ctr-vel2}.

\noindent\textit{Position estimate \eqref{ctr-est}.}
Since $\bX_i(0) = \bz_i(0)$, we obtain from \eqref{pv}
\[
  \bX_i(t) - \bz_i(t)
  = \ub{\int_0^t\Big(\dot\bX_i-\sum_{j\ne i}\Gamma_j\bK(\bX_{ij})\Big)\dd s}_{\term I}
  + \ub{\sum_{j\ne i}\Gamma_j\int_0^t
    \big(\bK(\bX_{ij})-\bK(\bz_i-\bz_j)\big)\dd s}_{\term{II}}.
\]
By \eqref{ctr-vel2}, we have
\[
  |\term I| \le C_T\nu^2\int_0^t s^2 \dd s = \frac{C_T} 3\nu^2t^3.
\]
For $\term{II}$, we use $|\bX_{ij}| \ge 3/4$, $|\bz_i-\bz_j| \ge 1$ and the identity
$|\bK(\bx)-\bK(\by)| = \frac{|\bx-\by|}{2\pi|\bx|\,|\by|}$ to obtain
\[
  |\term{II}| \ls \int_0^t\max_{j\ne i}
    \big|(\bX_i(s) - \bz_i(s)) - (\bX_j(s) - \bz_j(s))\big| \dd s
  \ls \int_0^t\max_k|\bX_k(s) - \bz_k(s)| \dd s.
\]
Combining the two bounds and taking the maximum over $i$, we obtain
\[
  \max_i|\bX_i(t) - \bz_i(t)|
  \le C_T\nu^2t^3 + C\int_0^t\max_k|\bX_k(s) - \bz_k(s)| \dd s.
\]
Gronwall's inequality then gives
$\max_i|\bX_i(t) - \bz_i(t)| \le C_T\nu^2t^3e^{Ct} \ls_T \nu^2t^3.$
\end{proof}

\subsection{Closing the bootstrap and proof of the main theorem}

\begin{proposition}[Improvement of the bootstrap bounds]\label{prop-b}
Assume \eqref{sep} and suppose that the bootstrap assumptions \eqref{b1}
and \eqref{b2} hold on $[0,t_*]$.
There exists $\nu_0 > 0$, depending only on $T$ and the circulations,
such that for $0 < \nu \le \nu_0$ and all $t \in [0,t_*]$, we have
\ba
  \max_i|\bX_i(t) - \bz_i(t)| &\le \frac 1 {16},
  \tag{B1$'$} \label{b1-new} \\
  \max_i\MM_{16}(W_i(t)) &\le \frac32\MM_{16}(G).
  \tag{B2$'$} \label{b2-new}
\ea
\end{proposition}

\begin{proof}
Let $C_T$ be a common constant in the position estimate of Proposition~\ref{prop-ctr}
and in \eqref{mo16}.
Since $C_T$ is independent of $\nu$ and $t_*$, we can choose $\nu_0 > 0$ so that
\beq\label{nu-small}
  \nu_0T \le 1, \qquad C_T\nu_0^2T^3 \le \frac 1 {16}, \qquad
  C_T\nu_0T \le \frac12\MM_{16}(G).
\eeq
At $t = 0$, both bounds follow from $\bX_i(0) = \bz_i(0)$ and $W_i(0) = G$.
Fix $0 < t \le t_*$.

\noindent\textit{Improvement of \eqref{b1}.}
We have
\[
  \max_i|\bX_i(t) - \bz_i(t)|
  \us{\text{Proposition~\ref{prop-ctr}}} \le C_T\nu^2t^3
  \us{\nu\le\nu_0,\,t\le T} \le C_T\nu_0^2T^3
  \us{\eqref{nu-small}} \le \frac 1 {16}.
\]

\noindent\textit{Improvement of \eqref{b2}.}
Using $W_i = G+f_i$, we obtain
\bas
  \max_i\MM_{16}(W_i(t))
  &\us{\eqref{mo-def1}} \le
    \MM_{16}(G) + \max_i\MM_{16}(f_i(t)) \\
  &\us{\eqref{mo16}} \le \MM_{16}(G) + C_T\nu t
    \us{\nu t\le\nu_0T} \le \MM_{16}(G) + C_T\nu_0T
    \us{\eqref{nu-small}} \le \frac32\MM_{16}(G).
\eas
\end{proof}

\begin{proof}[Proof of the main theorem]
Fix $0 < \nu \le \nu_0$ as in Proposition~\ref{prop-b}.
From section~\ref{boot}, we have $t_* > 0$.
Now Suppose that $t_* < T$.
At $t = t_*$, the improved bounds give
\[
  \max_i|\bX_i(t_*) - \bz_i(t_*)|
  \us{\eqref{b1-new}} \le \frac 1 {16} < \frac18, \qquad
  \max_i\MM_{16}(W_i(t_*))
  \us{\eqref{b2-new}} \le \frac32\MM_{16}(G) < 2\MM_{16}(G).
\]
For fixed $\nu$, the Gaussian bound on $w_i$ in the proof of Lemma~\ref{lem-ent}
and dominated convergence in \eqref{ctr-def} imply that $\bX_i$ and $\MM_{16}(W_i)$
are continuous for $t > 0$.
Thus \eqref{b1} and \eqref{b2} hold on $[0,t_*+\delta]$ for some $0 < \delta \le T-t_*$,
contradicting the maximality of $t_*$.
Hence $t_* = T$, and Proposition~\ref{prop-ctr} gives \eqref{ctr-est} on $(0,T]$.

\noindent\textit{Weighted $L^2$ estimate \eqref{w-est}.}
Take $\beta = c_T \le \frac14$ as in Lemma~\ref{lem-g}.
For $0 < t \le T$,
\[
  \bal
    \intR e^{\beta|\bxi|^2}|f_i|^2 \dxi
    &= \intR e^{\beta|\bxi|^2}(\sqrt{W_i} + \sqrt G)^2
      (\sqrt{W_i} - \sqrt G)^2 \dxi \\
    &\us{\eqref{g-decay},\,\beta=c_T\le\frac14} \le
      C_T\|\sqrt{W_i} - \sqrt G\|_{\Lxi 2}^2
      \us{\eqref{sqrt-est}} \le C_T\HH_i(t)
      \us{\eqref{ent-est}}{\ls_T}(\nu t)^2.
  \eal
\]

\noindent\textit{$L^1$ estimate \eqref{l1-est}.}
For $0 < t \le T$, we have
\bas
  &\norm{\omega(t)-\sum_{i=1}^N\frac{\Gamma_i}{\nu t}
    G\!\pa{\frac{\,\cdot-\bz_i(t)} \sqrtnut}}_{\Lx 1} \\*
  &\us{\mathmakebox[5.5em]{\eqref{ns-split}}} \le
    \sum_{i=1}^N|\Gamma_i|\norm{w_i(t)-\frac 1 {\nu t}
    G\!\pa{\frac{\,\cdot-\bz_i(t)} \sqrtnut}}_{\Lx 1} \\*
  &\us{\mathmakebox[5.5em]{\eqref{shift}}} \le
    \sum_{i=1}^N|\Gamma_i|\pa{\|f_i(t)\|_{\Lxi 1}+
    \|\nabla G\|_{\Lxi 1}\frac{|\bX_i(t)-\bz_i(t)|} \sqrtnut} \\*
  &\us{\mathmakebox[5.5em]{\eqref{l1-mo},\,\eqref{ctr-est}}} \le
    \sum_{i=1}^N|\Gamma_i|\pa{\sqrt{\frac{E_i(t)} 2}+
    C_T\frac{\nu^2t^3} \sqrtnut} \\*
  &\us{\mathmakebox[5.5em]{\eqref{mo-bound2}}}{\ls_T}
    \nu t + t(\nu t)^{\frac32}
    \us{\nu t\le1,\,t\le T}{\ls_T}\nu t.
\eas
\end{proof}

\paragraph*{Acknowledgments.}
The author is supported by the NSFC Excellent Young Scientists Fund (Overseas)
and the Research Start-up Fund of Shanghai Jiao Tong University.

\end{document}